\documentclass[preprint,11pt]{elsarticle}
\usepackage{graphicx} 
\usepackage{amssymb,amsmath,amsthm,mathtools}

\usepackage{xcolor}

\usepackage[mathscr]{eucal}
\usepackage[left=2.5cm,right=2.5cm,top=2.5cm,bottom=2.5cm]{geometry}

\usepackage{hyperref}
\usepackage{comment}

\usepackage{amsmath,amssymb,array,longtable}

\usepackage{mathrsfs}

\newcommand{\RR}{\mathbb{R}}

\newtheorem{theorem}{Theorem}

 \numberwithin{equation}{section}
\newtheorem{corollary}{Corollary}

\newtheorem{lemma}{Lemma}

\newtheorem{remark}{Remark}
        \usepackage{setspace}
\usepackage{stackengine,scalerel}

\usepackage{amssymb}

\DeclareMathOperator{\lap}{\Delta}
\newcommand{\flap}{(-\Delta)^s}

\newcommand{\wt}{H^{1}}

\DeclareMathOperator\x{\Bar{x}}

\usepackage[title]{appendix}
\usepackage{scalerel}[2014/03/10]
\usepackage{stackengine}
\def\dashint{\,\ThisStyle{\ensurestackMath{%
  \stackinset{c}{.2\LMpt}{c}{.5\LMpt}{\SavedStyle-}{\SavedStyle\phantom{\int}}}%
  \setbox0=\hbox{$\SavedStyle\int\,$}\kern-\wd0}\int}
\def\intavg{\,\ThisStyle{\ensurestackMath{%
  \stackinset{c}{.2\LMpt}{c}{.2\LMpt}{\SavedStyle-}{\SavedStyle\phantom{\int}}}%
  \setbox0=\hbox{$\SavedStyle\int\,$}\kern-\wd0}\int}

\usepackage{amssymb}

\usepackage{amsmath}

\begin{document}

\begin{frontmatter}
\title{ Regularity estimates for  a class of parabolic mixed local/nonlocal operators and applications}
\author[add1]{João Vitor da Silva}
		\ead{jdasilva@unicamp.br}
		\author[add1]{Ritabrata Jana}
		\ead{rito@unicamp.br}
		\author[add2]{Pedro Fellype Pontes\corref{cor1}}
		\ead{fellype.pontes@gmail.com}
		\cortext[cor1]{Corresponding Author}
		\address[add1]{Universidade Estadual de Campinas, Departamento de Matemática, Campinas 13083-859 -- Brazil}
  \address[add2]{Jilin University, School of Mathematics, Changchun 130012 -- People's Republic of China}
\date{}
\begin{abstract}
We establish Schauder-type regularity for parabolic equations governed by a mixed local--nonlocal operator of fractional order $s\in(0,1).$ For $1/2< s<1$, blow-up arguments yield spatial and temporal H\"older regularity for solutions with H\"older continuous data, together with an interior a priori Schauder estimate. The same method establishes continuity for merely bounded data. For some range of $s$, we derive higher-order Sobolev estimates for integrable data. For bounded weak solutions with bounded right-hand side, these estimates yield regularity up to the parabolic boundary. In the regime $0<s<1/2$, we also establish the interior and boundary regularity theory for H\"older continuous data. As an application, we establish improved growth estimates at interior branching points for a parabolic two-phase Alt--Phillips problem with mixed local and nonlocal diffusion.
\end{abstract}
\begin{keyword}
Mixed local-nonlocal operators, Parabolic equations, Interior regularity estimates, Regularity up to the boundary, Schauder estimates.
\end{keyword}

\end{frontmatter}

\section{Introduction}
Mixed local--nonlocal operators have attracted considerable interest in the last years, particularly in the study of interior and boundary regularity (cf. \cite{AAC26, AC23, BKK24, CD14, Das24, FM22, RV18} for some enlightening works). A prototypical example is
\begin{equation}\label{eq:mixedop}
    -Lu:=-\lap u+\flap u,
    \quad \text{for} \quad s\in(0,1).
\end{equation}
Here, the local component is the classical Laplacian operator, whereas the nonlocal component is the fractional Laplacian. For sufficiently regular functions $u:\mathbb R^N\to\mathbb R$ satisfying suitable integrability conditions at infinity, the latter is defined by
\begin{equation}\label{eq:fraclap}
    \flap u(x)
    :=
    \mathrm{C}_{N,s}\,\mathrm{P.V.}\!
    \int_{\mathbb R^N}
    \frac{u(x)-u(y)}{|x-y|^{N+2s}}\,dy,
    \quad \text{for} \quad  x\in\mathbb R^N,
\end{equation}
where $\mathrm{C}_{N,s}>0$ is the normalization constant.

The study of these integro-differential operators dates back several decades, see \cite{BCP68} for an enlightening work. By way of illustration, they arise naturally from stochastic models combining a classical random walk and a L\'{e}vy flight, i.e., when a  switches between these processes according to a prescribed probability, the limiting diffusion equation involves a mixed local--nonlocal operator; see the appendix of \cite{DPV23}. Applications include biological models \cite{DV21} and the references therein, as well as heat transport in magnetized plasmas \cite{BD13}, and in the analysis of eigenvalue problems driven by mixed $p$-diffusion and their limits as $p\to\infty$, including geometric characterizations and viscosity formulations of the limiting PDE, see \cite{BdaSM2022} and the references therein. Recent works have also addressed existence and multiplicity of weak solutions for equations driven by mixed $p$-diffusion with general critical nonlinearities, see \cite{daDFV2024} for an enlightening work.

Mixed local--nonlocal diffusion provides a natural framework for describing transport mechanisms that combine continuous motion with long-range dispersal. Whereas the corresponding elliptic equations describe stationary configurations, their evolutionary counterparts raise the question of how these competing mechanisms affect space--time regularization (see \cite{BPV25, BKK24, CD14, Das24, FR17, GK23,RV18} for some related works). This motivates the development of quantitative parabolic estimates that identify the regularity dictated by the local diffusion and the additional constraints imposed by nonlocal interactions.

Although the fractional component has order strictly below two, its treatment requires more than a formal comparison of differential orders. Parabolic rescaling reduces its coefficient, but spatial localization retains contributions from the solution outside the observation region. Establishing higher interior regularity therefore requires simultaneous control of the local derivatives and the exterior contribution, including its dependence on time. Near the boundary, the homogeneous exterior condition introduces a further difficulty, since extension by zero may generate singular behavior in the fractional term.

In this work, we establish quantitative interior estimates for weak solutions of
\begin{equation}\label{eq:main1}
    \partial_tu-Lu=f(t,x)
    \quad\text{in }\quad \mathfrak{I}\times \mathcal{K},
    \tag{$\mathscr P$}
\end{equation}
where $L$ defined in \eqref{eq:mixedop}, denotes the operator with mixed diffusion, $\mathfrak{I}\subset\mathbb R$ is a bounded open interval, $\mathcal{K}\subset\mathbb R^N$ is a bounded domain, and $f$ belongs to a suitable functional space.

For H\"older-continuous data and suitable global H\"older control of the solution, we obtain estimates of Schauder-type for the time derivative and the second spatial derivatives. For bounded solutions
and bounded forcing terms, we prove temporal and spatial H\"older estimates with exponents arbitrarily close to one and two, respectively. We also investigate global parabolic Sobolev regularity
for the homogeneous Dirichlet problem in the admissible parameter ranges specified below.

These results provide a quantitative framework for studying space--time regularity under mixed diffusion and for distinguishing interior smoothing from the effects of the exterior boundary condition. They also supply estimates needed in the analysis of nonlinear evolution equations, where regularity near the zero set cannot be inferred directly from stationary theory.

In conclusion, as a consequence of our approach, we also derive improved growth estimates at interior branching points for a class of evolution two-phase Alt--Phillips models with mixed local and nonlocal diffusion (cf. \cite[Theorem 1]{daSilvaJana2026} and \cite{DTU25}). These estimates for Alt--Phillips-type models are of independent mathematical interest and motivate further investigations of two-phase evolution problems with mixed diffusion. Moreover, related questions concerning regularity of solution  and free boundary behavior have been extensively studied for parabolic nonlocal obstacle problems
\cite{BarriosFigalliRosOton2018, CaffarelliFigalli2013, RosOtonTorresLatorre2024} and in the local scenario for the parabolic two-phase membrane problem \cite{ShahgholianUraltsevaWeiss2009}.

\subsection{Our main contributions}

Next, we state our main contributions in this manuscript.

\begin{theorem}\label{thm:interiorSchauder}
	Assume that $s\in(1/2,1).$ Consider $u$ a weak solution of \eqref{eq:main1} for $\mathfrak{I} \equiv (-1,0),$ $\mathcal{K}\equiv B_1.$ Let $\alpha\in(0,1)$ be such that $\alpha < 2s-1$. Setting
	\[
	\mathfrak{C}_\alpha
	:=
	\|u\|_{C^{\alpha/2,\alpha}_{t,x}((-1,0)\times\mathbb R^N)}
	+
	\|f\|_{C^{\alpha/2,\alpha}_{t,x}((-1,0)\times B_1)},
	\]
	we have
	\[
	\sup_{x\in B_{1/2}}\|u\|_{C^{1+\alpha/2}_t((-1/2,0))}
	+
	\sup_{t\in(-1/2,0)}\|u\|_{C^{2+\alpha}_x(B_{1/2})}
	\leq \mathrm{C}\,\mathfrak{C}_\alpha ,
	\]
	where $\mathrm{C}>0$ depends only on $N$, $s$, and $\alpha$.
\end{theorem}
When the data is merely bounded we also have the following estimate:
\begin{theorem}\label{thm:Interiorbdddata}
Assume that $s\in(1/2,1).$ Consider $u$ a weak solution of \eqref{eq:main1} for $\mathfrak{I} \equiv (-1,0),$ $\mathcal{K}\equiv B_1.$ Let $0<\epsilon<2$ and
\[
\mathfrak{C}_\epsilon:=
\|u\|_{L^\infty((-1,0)\times\mathbb{R}^N)}
+
\|f\|_{L^\infty((-1,0)\times B_1)}.
\]
Then
\[
\|u\|_{C_t^{1-\frac{\epsilon}{2}}
\left((-\frac12,0)\times B_{1/2}\right)}
+
\|u\|_{C_x^{2-\epsilon}
\left((-\frac12,0)\times B_{1/2}\right)}
\leq
\mathrm{C}\mathfrak{C}_\epsilon,
\]
for some constant $\mathrm{C}>0$ depending only on $N$, $s$, and $\epsilon$.
\end{theorem}
Next, we will study the Dirichlet problem given by
\begin{equation}\label{eq:P}
	\left\{
	\begin{aligned}
		\partial_t u - L u &= f && \text{in } Q_T \coloneqq (0,T)\times \Omega,\\
		u &= 0 && \text{in } [0,T)\times(\mathbb{R}^N\setminus\Omega),\\
		u(0,\cdot) &= 0 && \text{in } \Omega, t=0.
	\end{aligned}
	\right.
	\tag{P}
\end{equation}
To get the H\"{o}lder regularity of solution to problem \eqref{eq:P}, the main idea is to prove the following $W_p^{1,2}$-regularity theorem:
\begin{theorem}\label{W2p-reg}
		Let $\Omega$ be a $C^{1,1}$ domain in $\mathbb{R}^N$ and $s \in \left(0,\frac{N+1}{N+2}\right)$. If $f \in L^p(Q_T)$, where $p$ satisfies
		\begin{equation} \label{rangep}
			\left\{
			\begin{array}{rc}
				1<p<\infty, & \mbox{if} \ s\in \left(0,\frac{1}{2}\right]; \vspace{.2cm} \\
				N+2<p<\dfrac{N}{2s-1}, & \mbox{if}\ s\in \left(\frac{1}{2},\frac{N+1}{N+2}\right),
			\end{array}
			\right.
		\end{equation}
        and, $\|u\|_{L^p(Q_T)}<\infty,$
		then, the problem \eqref{eq:P}
		has a unique solution $u \in W_p^{1,2}(Q_T)$. Furthermore,
		$$\|u\|_{W_p^{1,2}(Q_T)} \le \mathrm{C}(p,s,N,\Omega)\Big(\|u\|_{L^p(Q_T)} + \|f\|_{L^p(Q_T)}\Big).$$
	\end{theorem}
Using the previous theorem, we obtain the following two boundary regularity results, the first for bounded data and the second for H\"older continuous data.
    \begin{theorem}\label{boundary_reg}
		Let $\Omega$ be a $C^{1,1}$ domain in $\mathbb{R}^N$, and $s \in (0,1)$. Assume that $u$ is a weak solution of
		\eqref{eq:P}
		for a given $f \in L^\infty(Q_T)$. If $u \in L^\infty(Q_T)$, then $u \in C_{t,x}^{\frac{1+\alpha}{2},{1+\alpha}}(\overline{Q_T})$ for any 
            $$\left\{
		\begin{array}{cl}
			\alpha \in (0,1), & \mbox{if} \ s\in \left(0,\frac{1}{2}\right]; \vspace{.1cm}\\
			\alpha \in \left(0,1-\dfrac{(N+2)(2s-1)}{N}\right), & \mbox{if}\ s\in \left(\frac{1}{2},\frac{N+1}{N+2}\right).
		\end{array}
		\right.$$
	\end{theorem}

    \begin{theorem}\label{thm:parabolic-schauder}
    Let $\Omega$ be a $C^{2,\alpha}$ domain in $\mathbb{R}^N$, and $s \in (0,1/2)$. Suppose that $u$ is the solution of \eqref{eq:P}. If $f(0,x)=0$ and $f\in C^{\alpha/2,\alpha}(\overline{Q_T})$ for $\alpha<1-2s$, then \( u\in C^{1+\frac{\alpha}{2},2+\alpha}(\overline{Q_T}). \) 
\end{theorem}

\subsection{An application in two-phase models of Alt-Phillips-type}
Mixed local--nonlocal evolution equations provide a natural framework for studying the interplay between local diffusion, long-range dispersal, and nonlinear reaction. For sublinear two-phase reactions,
a central question is the behavior of solutions near branching points, where the phases meet and the reaction is not locally Lipschitz (cf. \cite{DTU25}). The evolutionary problem presents additional challenges: spatial vanishing must be coupled with control of the time derivative, while the distinct orders of the diffusion terms preclude a common scaling invariance (cf.  \cite{DaSO19} and \cite{DaSOS18}). Although parabolic rescaling introduces a vanishing coefficient in front of the fractional term, controlling its contribution requires estimates on the rescaled solution outside the observation region. In this scenario, we establish improved growth estimates at interior branching points, linking stationary two-phase regularity theory to mixed diffusion evolution equations and quantifying the behavior of solutions near degenerate points of the evolving nodal set. 
 More precisely, in the final part of the paper, we establish improved regularity of solutions 
 \[
 \partial_tu-Lu  = \lambda_1 u_+^\gamma - \lambda_2 u_-^\gamma
 \]
 at interior \textbf{branching two-phase points}, namely at points $(t_0,x_0)\in\Omega_T$ satisfying
\[
  u(t_0,x_0) = 0, \quad \partial_t u (t_0,x_0)=0, \quad |Du(t_0,x_0)| = 0, \quad \text{and} \quad |D^2u(t_0,x_0)| = 0 .
\] 
We will use the backward parabolic cylinders
\[
  Q_r(t_0,x_0) = (t_0 - r^2,\, t_0] \times B_r(x_0), \quad \text{and}\quad Q_r = Q_r(0,0),
\]
with the usual one-sided interpretation at the terminal time.

Inspired in the recent manuscript due to da Silva-Jana \cite[Theorem 1]{daSilvaJana2026}, and dos Prazeres et~al.~\cite{DTU25} we are able to present the following higher estimate for an evolution two-phase Alt-Phillips free boundary problem.

\begin{theorem}\label{MThm}
Let $s\in (1/2,1)$ and $\gamma\in  (0,\min\{\frac{2s-1}{2s+1},1/3\}).$
Moreover, $u \in \wt(Q_1)\cap L^\infty (\RR^{N+1})$ weakly solves \begin{equation}\label{eqn:main1}
\partial_tu-Lu  = \sigma_\gamma(u):= \lambda_1 u_+^\gamma - \lambda_2 u_-^\gamma \quad \text{in}\quad Q_1,
\end{equation}
where $\lambda_1, \lambda_2 \ge 0$ with $\lambda_1 + \lambda_2 > 0$.
 Then there exist positive constants $\mathrm{C}_0$ and $r_0$, depending on $\lambda_i$, $s$, and the dimension, such that
\[
\sup_{Q_r(t_0,y_0)} |u| \leq \mathrm{C}_0\, r^{\frac{2}{1-\gamma}},
\]
for all $r < r_0<1$ and $(t_0,y_0) \in Q_{1/2} $ a branching point.
\end{theorem}
\subsection{Literature review and main novelties of our findings}

We now briefly review the regularity theory for parabolic equations of the form
\begin{equation}\label{eq:literature}
    \partial_t u-\mathcal{L}u=f(x,u).
\end{equation}
For local elliptic operators, such as the Laplacian or, more generally, quasilinear operators of the form 
\[\mathscr{L}u:=-\operatorname{div}(a(x,u)\nabla u),
\]the regularity theory is classical and well developed; see \cite{Krylov} and the references therein. We particularly like to mention the work in \cite{Sim97}, where a blow-up argument was employed to establish interior Schauder estimates for $a=1$. This technique also plays a central role in our analysis of parabolic equations driven by mixed local--nonlocal operators. The regularity theory for nonlocal parabolic equations has developed substantially in recent decades; see, for instance, \cite{RS16,CD14,GL23}. Of particular interest is the work of Fernández-Real and Ros-Oton \cite{FR17}, who used blow-up arguments to establish Schauder estimates for a general class of stable operators of the form
\begin{equation}\label{eq:stableop}
\mathfrak{L}u(t,x):=
\int_{\mathbb{S}^{N-1}}
\int_{\mathbb{R}}
\frac{
u(t,x+r\theta)+u(t,x-r\theta)-2u(t,x)
}{
|r|^{1+2s}
}\,dr\,d\mu(\theta),
\end{equation}
where \(\mu\) is a measure on \(\mathbb{S}^{N-1}\) satisfying
\[
0<\lambda
\leq
\inf_{\nu\in\mathbb{S}^{N-1}}
\int_{\mathbb{S}^{N-1}}
|\nu\cdot\theta|^{2s}\,d\mu(\theta),
\quad
\mu(\mathbb{S}^{N-1})\leq\Lambda,
\]
for some constants \(0<\lambda\leq\Lambda<\infty\).
Subsequently, Ros-Oton and Vivas \cite{RV18} employed blow-up techniques to obtain higher-order boundary Schauder estimates for nonlocal parabolic equations, including those driven by the fractional Laplacian \((-\Delta)^s\). These results provide important motivation for investigating the regularity of parabolic equations involving both local and nonlocal diffusion.
\par
 Recent contributions in the field of parabolic equations driven by mixed local--nonlocal operators include the study of the Cauchy problem in \cite{BPV25} and Fujita-type phenomena in \cite{KT26} among others. The regularity theory for mixed local--nonlocal operators has so far focused largely on elliptic problems (see \cite{SVWZ25,FM22,AC23} and the refernces therein). In this setting, \cite{AAC26} has investigated optimal boundary regularity for the elliptic mixed operator. More recently, \cite{PY25} obtains interior Schauder-type regularity together with boundary regularity under a similar data assumptions for more general type operators. By comparison, the parabolic regularity theory remains less developed. Existing results, including \cite{BZ24,Das24,GK23}, mainly concern interior Hölder and gradient Hölder regularity for homogeneous equations. The case of measure-valued data has also been considered in \cite{BKK24}, where gradient estimates are established. Two recent works are particularly close to the results of the present paper. In \cite{JD26}, the authors study the Dirichlet problem for the $\partial_t u-Lu=G(u)$ in $Q_T,$ for $L =\Delta-(-\Delta)^s$
under the assumption $G$ is $C^1$ and increasing. Combining \(L^2\)-\(L^\infty\) estimates with Campanato space embeddings, they prove that $\partial_tu\in C^{0,\alpha}_{\mathrm{loc}}((0,T)\times\Omega),$ and $u(t,\cdot)\in C^{2,\alpha}_{\mathrm{loc}}(\Omega),$ for every \(\alpha\in(0,1)\). In addition, the preprint \cite{CS26} establishes, by means of energy estimates, a regularity result closely related to the aforementioned Theorem \ref{thm:parabolic-schauder}.

Regarding two-phase free boundary problems, recently, dos Prazeres et~al.~\cite{DTU25} established improved regularity
at branching points for the two-phase nonlocal problem
\begin{equation}\label{fracop}
-(-\Delta)^s u = (u^+)^\gamma - (u^-)^\gamma
\quad \text{in}\quad \mathrm{B}_1,
\end{equation}
where \(0<\gamma<\tfrac{1}{3}\) and \(s>1-\tfrac{\gamma}{2}\).
They extended this analysis to the fully nonlinear
integro-differential equation
\[
F(D^{2s}u) = (u^+)^\gamma - (u^-)^\gamma
\quad \text{in } \mathrm{B}_1,
\]
where \(F\) is elliptic and \(D^{2s}u(x)\) denotes the matrix with entries
\[
(D^{2s}u(x))_{ij}
=
\int_{\mathbb{R}^n}
\frac{
\bigl[u(x+y)+u(x-y)-2u(x)\bigr]
\langle e_i,y\rangle \langle e_j,y\rangle
}{
|y|^{n+2s+2}
}\,dy.
\]
For the same range of \(\gamma\) and \(s\), they obtained analogous regularity improvements at branching points.

Finally, da Silva and Jana~\cite{daSilvaJana2026} studied a two-phase dead-core free boundary problem governed by the mixed local--nonlocal equation
\[
\Delta u+\kappa(-\Delta)^s u
=\lambda_1u_+^\gamma-\lambda_2u_-^\gamma.
\]
Under suitable restrictions on $s,\gamma\in(0,1)$, they established improved growth estimates at interior branching points, where $u$, $Du$, and $D^2u$ vanish. Specifically, they proved that
\[
\sup_{B_r(x_0)}|u|\leq \mathrm{C}r^{\frac{2}{1-\gamma}}
\]
for sufficiently small $r$, quantifying the enhanced vanishing of solutions at these points.

These scenarios served as motivation for our exploration of improved estimates in evolution Alt-Phillips-type models  governed by mixed diffusion.
\par

{\bf Novelties and significance:} The current manuscript provides the following novelties, distinctions and contributions:
\begin{enumerate}
    \item[\checkmark] Quantitative interior Schauder estimates for independently prescribed H\"older forcing in the regime $s>1/2$.

    \item[\checkmark] Interior near-second-order spatial regularity for merely bounded forcing terms;

    \item[\checkmark] The proposed global Sobolev framework and its consequences for boundary gradient regularity over the full fractional range.

    \item[\checkmark] One of main distinction is therefore the combination of quantitative interior estimates for general forcing with a Sobolev-based approach to boundary regularity, rather than semilinear evolution or long-time symmetry.
    
	\item[\checkmark] The robustness of our approach lies in combining blow-up compactness with Liouville-type rigidity. Inspired by the strategies of Pontes-Yang, Ros-Oton--Vivas and Simon (see \cite{PY25}, \cite{RV18}, and \cite{Sim97}), the argument reduces quantitative regularity estimates to the classification of global limiting profiles. Its implementation in the mixed local--nonlocal setting, however, requires additional control of nonlocal tails and localization errors, together with careful tracking of the distinct scaling orders of the two diffusion mechanisms. These features prevent a direct application of the purely local theory and require a compactness framework adapted to the mixed operator.
	
	\item[\checkmark] We establish improved growth estimates at interior branching points for a parabolic two-phase Alt--Phillips problem with mixed local and nonlocal diffusion, a result of independent interest.
	
	\item[\checkmark] We prove the existence and uniqueness of weak solutions to an evolution equation combining local and fractional diffusion subject to homogeneous exterior Dirichlet conditions.
\end{enumerate}

\par 
\textbf{Notations:}
Throughout the paper we assume $0<s<1$ and $N\ge 2$, and we fix $L := \Delta - (-\Delta)^s$ unless stated otherwise. The letters $\mathrm{C}$, $k$, and $\mathrm{M}$ denote positive constants whose values may change from line to line. The set $\Omega\subset\mathbb{R}^N$ is a bounded open set with $C^{1,1}$ boundary, and $Q_T := (0,T)\times\Omega$ for $T>0$. For $x_0\in\mathbb{R}^N$ and $R>0$, $B_R(x_0)$ is the open ball of radius $R$ centered at $x_0$; we write $B_R$ when the center is irrelevant. For functions $u,v$ of $x$ (the time variable acting as a parameter) and a measurable set $E\subset\mathbb{R}^N\times\mathbb{R}^N$, we define
\begin{equation*}
	\mathfrak{A}_2(u,v) := \int_{\Omega} \nabla u\cdot\nabla v\,dx,
	\quad \text{and} \quad
	\mathcal{A}_2(u,v;E) := \iint_{E} \frac{(u(x)-u(y))\,(v(x)-v(y))}{|x-y|^{N+2s}}\,dx\,dy .
\end{equation*}
\section{Preliminaries}
\subsection{Functional setup}
Throughout this paper, we use the standard parabolic Hölder seminorms and regularity norms. We collect their definitions and some basic properties that will be used in the sequel. Let $I\subset\mathbb{R}$ and $\Omega\subset\mathbb{R}^N$ be intervals and domains, respectively. For $\alpha,\beta\in(0,1)$, we define
\begin{equation*}
[u]_{C^{\beta,\alpha}_{t,x}(\mathfrak{I}\times\Omega)}
:=
\sup_{\substack{t,t'\in \mathfrak{I},\ x,x'\in\Omega\\
(t,x)\neq(t',x')}}
\frac{|u(t,x)-u(t',x')|}
{|t-t'|^\beta+|x-x'|^\alpha}.
\end{equation*}
We also introduce the separate Hölder seminorms in time and space:
\begin{equation*}
    \begin{aligned}
      [u]_{C^\beta_t(\mathfrak{I}\times\Omega)}
&:=
\sup_{x\in\Omega}
\sup_{\substack{t,t'\in \mathfrak{I}\\t\neq t'}}
\frac{|u(t,x)-u(t',x)|}{|t-t'|^\beta}, \quad \text{and}\quad   [u]_{C^\alpha_x(\mathfrak{I}\times\Omega)}:=
\sup_{t\in \mathfrak{I}}
\sup_{\substack{x,x'\in\Omega\\x\neq x'}}
\frac{|u(t,x)-u(t,x')|}{|x-x'|^\alpha}.
    \end{aligned}
\end{equation*}
The corresponding one-variable seminorms are denoted by $[w]_{C^\beta(\mathfrak{I})}$ and $[v]_{C^\alpha(\Omega)}$, respectively. These seminorms satisfy the equivalence $[u]_{C^{\beta,\alpha}_{t,x}(\mathfrak{I}\times\Omega)}
\asymp
[u]_{C^\beta_t(\mathfrak{I}\times\Omega)}
+
[u]_{C^\alpha_x(\mathfrak{I}\times\Omega)},$
where the equivalence constants depend only on $\alpha$ and $\beta$.
\par
Next, let $\alpha\in(0,1)$. For sufficiently regular functions $u$ on
$\mathfrak{I}\times\Omega$, we define the parabolic Schauder seminorm
\begin{equation}\label{eq:seminorm}
\begin{aligned}
[u]_{\mathfrak{I}\times\Omega}^{1+\frac{\alpha}{2},\,2+\alpha}
:={}&
[\partial_tu]_{C^{\frac{\alpha}{2},\alpha}_{t,x}(\mathfrak{I}\times\Omega)}
+
[D_x^2u]_{C^{\frac{\alpha}{2},\alpha}_{t,x}(\mathfrak{I}\times\Omega)}
+
[\nabla_xu]_{C^{\frac{1+\alpha}{2}}_t(\mathfrak{I}\times\Omega)}.
\end{aligned}
\end{equation}
Here, the seminorm of a vector- or matrix-valued function is understood
componentwise, and $D_x^2u$ denotes the spatial Hessian. We equip this space with the norm
\begin{equation*}
\begin{aligned}
\|u\|_{\mathfrak{I}\times\Omega}^{1+\frac{\alpha}{2},\,2+\alpha}
:={}&
\|\partial_tu\|_{L^\infty(\mathfrak{I}\times\Omega)}
+\|\nabla_xu\|_{L^\infty(\mathfrak{I}\times\Omega)}
+\|D_x^2u\|_{L^\infty(\mathfrak{I}\times\Omega)}
+[u]_{\mathfrak{I}\times\Omega}^{1+\frac{\alpha}{2},\,2+\alpha}.
\end{aligned}
\end{equation*}
We next introduce a lower-order regularity seminorm. For
$\epsilon\in(0,1)$, set
$$[u]_{\mathfrak{I}\times\Omega}^{1-\frac{\epsilon}{2},\,2-\epsilon}
:=
[\partial_tu]_{C^{1-\frac{\epsilon}{2}}_t(\mathfrak{I}\times\Omega)}
+
[\nabla_xu]_{C^{\frac{1-\epsilon}{2},\,1-\epsilon}_{t,x}
(\mathfrak{I}\times\Omega)}.$$
The associated norm is defined by
\begin{equation*}
\begin{aligned}
\|u\|_{\mathfrak{I}\times\Omega}^{1-\frac{\epsilon}{2},\,2-\epsilon}
:={}&
\|u\|_{L^\infty(\mathfrak{I}\times\Omega)}
+\|\nabla_xu\|_{L^\infty(\mathfrak{I}\times\Omega)}
+
[u]_{\mathfrak{I}\times\Omega}^{1-\frac{\epsilon}{2},\,2-\epsilon}.
\end{aligned}
\end{equation*}
In particular, we use the shorthand $\|u\|_{C^{0,1}_{t,x}(\mathfrak{I}\times\Omega)}
:=
\|u\|_{L^\infty(\mathfrak{I}\times\Omega)}
+\|\nabla_xu\|_{L^\infty(\mathfrak{I}\times\Omega)}.$
The preceding norms satisfy the following interpolation inequality:
for every $\kappa>0$, there exists a constant
$\mathrm{C}=\mathrm{C}(\kappa,N,\epsilon)$ such that
\begin{equation}\label{eq:interpolation}
\begin{aligned}
\|u\|_{C^{1,1}_{t,x}((-1,0)\times B_1)}
&\leq
\kappa
[u]_{(-1,0)\times B_1}^{1+\frac{\alpha}{2},\,2+\alpha}
+
\mathrm{C}\|u\|_{L^\infty((-1,0)\times B_1)}.
\\
    \|u\|_{C^{0,1}_{t,x}((-1,0)\times B_1)}
&\leq
\kappa
[u]_{(-1,0)\times B_1}^{1-\frac{\epsilon}{2},\,2-\epsilon}
+
\mathrm{C}\|u\|_{L^\infty((-1,0)\times B_1)}.
\end{aligned}
\end{equation}
Finally, let $\eta=\eta(x)$ be a spatial cutoff function. The product
estimate for the parabolic Hölder seminorm reads
\begin{equation}\label{eq:product}
\begin{aligned}
[\eta u]_{C^{\beta,\alpha}_{t,x}(\mathfrak{I}\times\Omega)}
\leq \mathrm{C}\Big(
&\|\eta\|_{C^\alpha(\Omega)}
\|u\|_{L^\infty(\mathfrak{I}\times\Omega)}
+
\|\eta\|_{L^\infty(\Omega)}
[u]_{C^{\beta,\alpha}_{t,x}(\mathfrak{I}\times\Omega)}
\Big),
\end{aligned}
\end{equation}
where $\mathrm{C}>0$ depends only on $\alpha$ and $\beta$. We define in this case
\[
[w]_{C_{t,x}^{\frac{1+\alpha}{2},1+\alpha}(\mathfrak{I}\times\Omega)}
:=
[w]_{C_t^{\frac{1+\alpha}{2}}(\mathfrak{I}\times\Omega)}
+
[\nabla w]_{C_{t,x}^{\frac{\alpha}{2},\alpha}(\mathfrak{I}\times\Omega)},
\]
and
\[
\|w\|_{C_{t,x}^{\frac{1+\alpha}{2},1+\alpha}(\mathfrak{I}\times\Omega)}
=
\|w\|_{L^\infty(\mathfrak{I}\times\Omega)}
+
\|\nabla w\|_{L^\infty(\mathfrak{I}\times\Omega)}
+
[w]_{C_{t,x}^{\frac{1+\alpha}{2},1+\alpha}(\mathfrak{I}\times\Omega)}.
\]
We are going to need the case
\(\alpha+\beta+1\) possibly bigger than \(2\). In that case, we set
\[
\begin{aligned}
[w]_{C_{t,x}^{\frac{\alpha+\beta+1}{2},\alpha+\beta+1}(\mathfrak{I}\times\Omega)}
:={}&
[\partial_t w]_{C_{t,x}^{\frac{\alpha+\beta-1}{2},\alpha+\beta-1}(\mathfrak{I}\times\Omega)}
+
[\nabla w]_{C_t^{\frac{\alpha+\beta}{2}}(\mathfrak{I}\times\Omega)}
+
[D_x^2w]_{C_{t,x}^{\frac{\alpha+\beta-1}{2},\alpha+\beta-1}(\mathfrak{I}\times\Omega)}.
\end{aligned}
\]
and
\[
\|w\|_{C_{t,x}^{\frac{1+\alpha}{2},1+\alpha}(\mathfrak{I}\times\Omega)}
=
\|w\|_{L^\infty(\mathfrak{I}\times\Omega)}
+
\|\nabla w\|_{L^\infty(\mathfrak{I}\times\Omega)}
+
\|D^2w\|_{L^\infty(\mathfrak{I}\times\Omega)}
+
[w]_{C_{t,x}^{\frac{1+\alpha}{2},1+\alpha}(\mathfrak{I}\times\Omega)}.
\]
Let $\mathscr{X}$ be any Banach space and consider $a,b \in \mathbb{R}$. We define $L^p(a,b;\mathscr{X})$ as the space of all measurable functions $v : (a,b) \to \mathscr{X}$ such that
	$$
\|v\|_{L^p(a,b;\mathscr{X})} \coloneqq \left(\int_a^b \|v(t)\|_{\mathscr{X}}^p\, dt \, \right)^{\frac{1}{p}}.
    $$
Next, we define the parabolic Sobolev space $W_p^{1,2}(U)$, for some $U\subset\mathbb{R}^{N+1}$, by all measurable functions $v : U \to \mathbb{R}$ such that 
	\begin{equation*}
		\|v\|_{W_p^{1,2}(U)} \coloneqq \sum_{\substack{|\alpha| +2\rho \le 2 \\ \rho \le 1}} \|D^\alpha \partial_t^\rho v\|_{L^p(U)} < \infty.
	\end{equation*}
Let us recall the definition of Bessel potential spaces, which will be useful in section \ref{Sec5}. For a full treatment, we refer the reader to \cite[Chapters 2 and 6]{Abels}. We define the Bessel Potential space, for and $p>1$, by
		$$H_p^{2s}(\mathbb{R}^N) \coloneqq \big\{u \in L^p(\mathbb{R}^N)\;\; : \;\; (\mathrm{Id}-\Delta)^{s}u \in L^p(\mathbb{R}^N)\big\},$$
	endowed by norm
		$$\|u\|_{H_p^{2s}(\mathbb{R}^N)} \coloneqq \|(\mathrm{Id}-\Delta)^{s}u\|_{L^p(\mathbb{R}^N)},$$
	which is equivalent to the norm
		$$\|u\|\coloneqq \|u\|_{L^p(\mathbb{R}^N)} + \|(-\Delta)^{s}u\|_{L^p(\mathbb{R}^N)}.$$
	Furthermore, the operator $(\mathrm{Id}-\Delta)^{s}$ is formally defined by
		$$(\mathrm{Id}-\Delta)^{s}u \coloneqq \int_{\mathbb{R}^N}(1+|\xi|^2)^{s}\mathfrak{c}_\xi(u) e^{i\xi\cdot x}\, d\xi,$$
	where $\mathfrak{c}_\xi(u)$ are the Fourier coefficients of $u : \mathbb{R}^N \to \mathbb{R}$ defined by
		$$\mathfrak{c}_\xi(u)\coloneqq \dfrac{1}{(2\pi)^N}\int_{\mathbb{R}^N} u(x) e^{-i\xi \cdot x}\, dx.$$
        We can define our solution space as
    \begin{equation}
        \begin{aligned}
            \mathcal{X}(Q_T) \coloneqq \big\{v \in W_2^{1,2}(\mathbb{R}^N)\cap L^2(0,T;H^s(\mathbb{R}^N)) \;\; : \;\; v =0 \,\,\, \mbox{a.e. in }\,\,\, (0,T)\times(\mathbb{R}^N\setminus\Omega)\big\}.
        \end{aligned}
    \end{equation}
    We would like to point out that we understand $\partial_t u -Lu \ge(\le) f$ weakly in $Q_T $ if
	$$\int_0^T \int_\Omega \partial_t u\, \varphi\, dx\,dt + \int_0^T \int_\Omega\nabla u \cdot \nabla\varphi\, dx\,dt + \int_0^T\int_{\mathbb{R}^N} u(-\Delta)^s \varphi\, dx\, dt \ge(\le) \int_0^T \int_\Omega f \varphi$$
for any nonnegative function $\varphi \in \mathcal{X}(Q_T)$.
\subsection{Scaling properties}
For $\rho>0$, define the parabolically rescaled function $u_\rho(t,x):=u(\rho^2t,\rho x).$
Whenever the rescaled domains are well defined, the Schauder seminorm
satisfies
\begin{equation}\label{eq:schauder-scaling}
[u_\rho]_{\mathfrak{I}\times\Omega}^{1+\frac{\alpha}{2},\,2+\alpha}
=
\rho^{2+\alpha}
[u]_{(\rho^{-2}\mathfrak{I})\times(\rho^{-1}\Omega)}
^{1+\frac{\alpha}{2},\,2+\alpha}.
\end{equation}
Similarly, the lower-order seminorm has the scaling property
\begin{equation}\label{eq:scaling}
[u_\rho]_{\mathfrak{I}\times\Omega}^{1-\frac{\epsilon}{2},\,2-\epsilon}
=
\rho^{2-\epsilon}
[u]_{(\rho^{-2}\mathfrak{I})\times(\rho^{-1}\Omega)}
^{1-\frac{\epsilon}{2},\,2-\epsilon}.
\end{equation}

\subsection{Technical Lemma}
\begin{lemma}\label{lem:convergence}
    Let $s\in(0,1)$ be fixed. Consider a
sequence of operators $(L_k)_{k\in\mathbb{N}}$ of the form
\begin{equation*}
    -L_ku=-\lap u + \rho_k^{2(1-s)}\flap u
\end{equation*}
where $(\rho_k)_{k\in\mathbb{N}}$ be a sequence such that $\rho_k\to 0^{+}$ as $k\to\infty.$
 Let $(u_k)_{k\in\mathbb{N}}\subset C^{1,2}_{t,x}(\mathfrak{I}\times \mathcal{K}) $ and
$(f_k)_{k\in\mathbb{N}}$ be sequences of functions satisfying
\begin{equation*}
\partial_t u_k-L_k u_k=f_k
\quad\text{in}\quad  \mathfrak{I}\times \mathcal{K}
\end{equation*}
in the weak sense, where $\mathfrak{I}\subset(-\infty,0]$ is a bounded interval and
$\mathcal{K}\subset\mathbb{R}^N$ is a bounded domain.
 Assume that there exist functions $u$
and $f$ such that
\begin{enumerate}
    \item $u_k\longrightarrow u$ uniformly on compact subsets of $ (-\infty,0]\times\mathbb{R}^N;$
    \item $f_k\longrightarrow f$ uniformly in $\mathfrak{I}\times \mathcal{K};$
    \item for some $0<\beta<2s,$ $\varepsilon>0$ and $\mathrm{C}>0$, $\displaystyle \sup_{t\in \mathfrak{I}}|u_k(t,x)|
    \leq \mathrm{C}\bigl(1+|x|^{\beta}\bigr),$ $x\in\mathbb{R}^N.$
\end{enumerate}
Then the limit function $u$ satisfies $\partial_t u-\lap u=f$ in $ \mathfrak{I}\times \mathcal{K},$ in the weak sense.
\end{lemma}
\begin{proof}
 Since $u_k\to u$ uniformly on compact subsets of
$(-\infty,0]\times\mathbb{R}^N$ and $\beta<2s$ , we have, for every test function
$\varphi\in C_c^{1,\infty}(\mathfrak{I} \times \mathcal{K})$, 
\[ \int_{{\color{teal}\Omega}}  \partial_t u_k\;\varphi \to \int_{\Omega}  \partial_t u\;\varphi,
\quad 
\mathfrak{A}_2(u_k,\varphi) \to \mathfrak{A}_2(u,\varphi)
\text{ and }
\mathcal{A}_2(u_k,\varphi,\RR^{2N}) \to \mathcal{A}_2(u,\varphi,\RR^{2N}).
\]
Moreover, since $\rho_k^{2(1-s)}\to 0 $, it follows that $\rho_k^{2(1-s)} \mathcal{A}_2(u_k,\varphi,\RR^{2N}) \to 0. $
Furthermore, the locally uniform convergence $f_k\to f$ in
$\mathfrak{I}\times \mathcal{K}$ yields $\int_{\Omega} f_k\;\varphi \to \int_{\Omega} f\;\varphi.$
Consequently, passing the limit in the weak formulation of the
equation satisfied by $u_k$, we conclude that $\partial_t u-\Delta u=f$ in the weak sense.
\end{proof}

\begin{lemma}\label{lem:Liouvelli}
Let $u$ be a solution of the heat equation
\[
\partial_t u-\Delta u=0
\quad\text{in}\quad (-\infty,0] \times \mathbb{R}^N.
\]
Moreover for some $0<\beta<2,$ and $\mathrm{C}>0$, $|u(t,x)|
    \leq \mathrm{C}\bigl(|t|^{\beta/2}+|x|^{\beta}\bigr),$ $x\in\mathbb{R}^N$ and $t\in(-\infty,0].$ Then
 $u$ is a polynomial in $x$ of degree at most $1$.
\end{lemma}
\begin{proof}
Fix $(t_0,x_0)\in (-\infty,0] \times \mathbb{R}^N$. For $R>0$, consider the backward parabolic cylinder $Q_R(t_0,x_0)
:=(t_0-R^2,t_0]\times B_R(x_0).$ Since $u$ is defined in $(-\infty,0] \times \mathbb{R}^N$, we have $Q_R(t_0,x_0)\subset (-\infty,0] \times \mathbb{R}^N$ for every $R>0$. By the interior derivative estimates \cite[Theorem 9, chapter 2]{Evan22} for the heat equation, for every multi-index $\gamma$ with $|\gamma|=2$,
    \[
    \bigl|D_x^\gamma u(t_0,x_0)\bigr|
    \leq
    \frac{\mathrm{C}_\gamma}{R^3}
    \|u\|_{L^\infty(Q_R(t_0,x_0))},
    \]
where $\mathrm{C}_\gamma$ depends only on $N$ and $\gamma$. On the other hand, for
$(t,x)\in Q_R(t_0,x_0)$,
\[
|x|\leq |x_0|+R, |t|\leq |t_0|+R^2
\]
Hence, by the growth assumption, $\|u\|_{L^\infty(Q_R(t_0,x_0))}
\leq
\mathrm{C}\bigl((|t_0|+R)^{\beta/2}+(|x_0|+R)^\beta\bigr).$
It follows that
\[
\bigl|D_x^\gamma u(t_0,x_0)\bigr|
\leq
\mathrm{C}\mathrm{C}_\beta
\frac{(|t_0|+R)^{\beta/2}+(|x_0|+R)^\beta}{R^3}.
\]
Since $\beta<2$, we have
\[
\lim_{R\to\infty}
\frac{(|t_0|+R)^{\beta/2}+(|x_0|+R)^\beta}{R^3}
=0.
\]
Therefore, $D_x^\gamma u(t_0,x_0)=0$ for every $|\gamma|=2.$
As $(t_0,x_0)$ was arbitrary,
\[
D_x^\gamma u\equiv0
\quad\text{in}\quad (-\infty,0]\times\mathbb{R}^N, \quad \text{for}
\quad |\gamma|=2.
\]
Thus, for each $t\leq0$, the function $x\mapsto u(t,x)$ is a polynomial of degree at most $1$. Consequently, we may write $u(t,x) = b(t)\cdot x+c(t).$ Substituting this expression into the heat equation yields $b'(t)\cdot x+c'(t) = 0.$ Since this identity holds for every $x\in\mathbb{R}^N$, comparison of the coefficients of the polynomial in $x$ gives
    \[b'(t)=0\quad \mbox{and} \quad c'(t)=0.\]
Hence there exist a vector $b_0\in\mathbb{R}^N$, and a constant $c_0\in\mathbb{R}$ such that $b(t)=b_0,$ $c(t)=c_0.$ Therefore
\[
u(t,x)
=
b_0\cdot x+c_0.
\]
This proves that $u$ is a polynomial in $x$ of degree at most $1$.
\end{proof}

\begin{lemma}\label{lem:polyliouvelli}
Let $u:\mathbb{R}\times\mathbb{R}^N\to\mathbb{R}$ be a continuous function. Suppose
that there exists $\mathrm{N}_0\in\mathbb{N}$ such that, for every
$\tau\in(-1,0)$ and $h\in B_1$, the function $(t,x)\longmapsto u(t+\tau,x+h)-u(t,x)$
is a polynomial in $(t,x)$ of degree at most $\mathrm{N}_0$. Then $u$ is a
polynomial in $(t,x)$ of degree at most $\mathrm{N}_0+1$.
\end{lemma}
\begin{proof}
For notational convenience, set $z=(t,x)\in\mathbb{R}^{N+1},$ and $a=(\tau,h)\in(-1,0)\times B_1.$ By hypothesis, the finite difference $\delta_a u(z):=u(z+a)-u(z)$ is a polynomial in $z$ of degree at most $\mathrm{N}_0$. Consequently, for every
multi-index $\alpha\in\mathbb{N}_0^{N+1}$ with $|\alpha|=\mathrm{N}_0+1$, we have $D^\alpha(\delta_a u(z))=0,$
which yields
\[
D^\alpha u(z+a)=D^\alpha u(z)
\quad
\text{for every}\quad a\in(-1,0)\times B_1.
\]
We next show that $D^\alpha u$ is constant. Given
$a_1,a_2\in(-1,0)\times B_1$, the preceding identity implies
\[
D^\alpha u(z+a_1)=D^\alpha u(z)
=D^\alpha u(z+a_2).
\]
Replacing $z$ with $z-a_2$, we deduce that $D^\alpha u(z+a_1-a_2)=D^\alpha u(z).$ Since the set $\bigl((-1,1)\times B_1\bigr)$ contains a neighborhood of the origin in $\mathbb{R}^{N+1}$, the function $D^\alpha u$ is invariant under all sufficiently small translations. By iterating these translations, we conclude that
\[
D^\alpha u(z')=D^\alpha u(z)
\quad
\text{for all }\quad z,z'\in\mathbb{R}^{N+1}.
\]
Thus, for every multi-index $\alpha$ with $|\alpha|=\mathrm{N}_0+1$, $D^\alpha u\equiv \mathrm{c}_\alpha$ for some constant $\mathrm{c}_\alpha\in\mathbb{R}$. Differentiating once more 
\[
D^\beta u\equiv0
\quad
\text{for every multi-index }\beta
\text{ with }|\beta|=\mathrm{N}_0+2.
\]
Therefore, $u$ is a polynomial in $(t,x)$ of degree at most $\mathrm{N}_0+1$.
\end{proof}
\section{Interior regularity for continuous data}\label{sec:intSchauder}
We begin by establishing an a priori regularity estimate for smooth solutions; the Schauder-type estimate then follows from it.
\begin{lemma}\label{lem:blowup}
	Assume $s\in(1/2,1)$ and let $-Lv=-\lap v + \flap v$. Moreover we assume that $v\in C_c^\infty\bigl((-\infty,0]\times\mathbb{R}^N\bigr)$ satisfies
	\[
	\partial_tv-Lv=f
	\quad\text{in}\quad (-1,0)\times B_1,
	\]
	where $f\in C^{\frac\alpha2,\alpha}_{t,x}\bigl((-1,0)\times B_1\bigr)$, for a given $0<\alpha <2s-1$. Then, for every $\delta>0$, we have
	   $$[v]_{\left((-2^{-2},0)\times B_{1/2}\right)}^{1+\frac\alpha2,\,2+\alpha}
			\leq{}
			\delta\,
			[v]_{\left((-1,0)\times\mathbb{R}^N\right)}^{1+\frac\alpha2,\,2+\alpha}
			+\mathrm{C}\Big(\|v\|_{C^{1,2}_{t,x}
				\left((-1,0)\times B_1\right)}
			+[f]_{C^{\frac\alpha2,\alpha}_{t,x}
				\left((-1,0)\times B_1\right)}\Big).$$
	Here, the constant $\mathrm{C}>0$ depends only on
	$\delta$, $N$, $s$, and $\alpha$. 
\end{lemma}
\begin{proof}
	We argue by contradiction. Suppose that, for a fixed $\delta>0$, the estimate fails for every constant $\mathrm{C}>0$. Then, for each $k\in\mathbb{N}$, there exist
	functions
	\[
	w_k\in C_c^\infty\bigl((-\infty,0]\times\mathbb{R}^N\bigr),\quad \text{and} \quad 
	f_k\in C^{\frac\alpha2,\alpha}_{t,x}\bigl((-1,0)\times B_1\bigr),
	\]
	such that 
	\[
	\partial_t w_k-L w_k=f_k
	\quad\text{in} \quad (-1,0)\times B_1,
	\]
	and
	\begin{equation}\label{eq:contradiction}
		\begin{aligned}
			[w_k]_{\left((-2^{-2},0)\times B_{1/2}\right)}^{1+\frac\alpha2,\,2+\alpha}
			>{}&
			\delta\,
			[w_k]_{\left((-1,0)\times\mathbb{R}^N\right)}^{1+\frac\alpha2,\,2+\alpha}
			\\
			&\quad
			+k\left(
			\|w_k\|_{C^{1,2}_{t,x}
				\left((-1,0)\times B_1\right)}
			+[f_k]_{C^{\frac\alpha2,\alpha}_{t,x}
				\left((-1,0)\times B_1\right)}
			\right).
		\end{aligned}
	\end{equation}
Now, recalling the definition of the parabolic H\"{o}lder seminorm (see \eqref{eq:seminorm}), and applying directly the definition of the Hölder seminorms, one may ensure the existence of points $x_k,y_k\in B_{1/2},$ and $t_k,s_k\in(-2^{-2},0)$, such that
	\begin{eqnarray}\label{fine}
		\frac14\,
		[w_k]_{\left((-2^{-2},0)\times B_{1/2}\right)}^{1+\frac\alpha2,\,2+\alpha}
		&<& \frac{\left|\partial_t w_k(t_k,x_k)
			-\partial_t w_k(s_k,y_k)\right|}
		{|t_k-s_k|^\frac\alpha2+|x_k-y_k|^\alpha} +
		\frac{\left| D_x^2 w_k(t_k,x_k)- D_x^2w_k(s_k,y_k)\right|}
		{|t_k-s_k|^\frac\alpha2+|x_k-y_k|^{\alpha}}\nonumber \\
		&& + \frac{\left|\nabla_x w_k(t_k,x_k)
			-\nabla_x w_k(s_k,x_k)\right|}
		{|t_k-s_k|^{\,\frac{1+\alpha}{2}}}\nonumber\\
		&\eqcolon& \mathfrak{A} + \mathfrak{B} + \mathfrak{C}.
	\end{eqnarray}
	Next, define $\rho_k:=|t_k-s_k|^{\frac{1}{2}}+|x_k-y_k|$. We claim that, after a possibly replacing $x_k$ by another point in $B_{1/2}$, we have
		\begin{eqnarray}\label{claim1}
			\frac{1}{8}[w_k]_{\left((-2^{-2},0)\times B_{1/2}\right)}^{1+\frac\alpha2,\,2+\alpha}
				&<&\frac{\left|\partial_t w_k(t_k,x_k)
					-\partial_t w_k(s_k,y_k)\right|}
				{\rho_k^\alpha}
				+\frac{\left| D_x^2 w_k(t_k,x_k)- D_x^2 w_k(s_k,y_k)\right|}
				{\rho_k^{\alpha}} \nonumber
				\\
				&&+\frac{\left|\nabla_x w_k(t_k,x_k)
					-\nabla_x w_k(s_k,x_k)\right|}
				{\rho_k^{\,1+\alpha}}.
		\end{eqnarray}
		Indeed, first recall that $a^\alpha + b^\alpha \ge (a+b)^\alpha$ for any $a,b>0$ and $\alpha \in (0,1)$. Thus,
		$$\rho_k^\alpha \le |t_k-s_k|^{\frac{\alpha}{2}}+|x_k-y_k|^\alpha.$$
		Now, suppose that $\mathfrak{A} + \mathfrak{B} \ge \mathfrak{C}$ in \eqref{fine}. In this case,
		\begin{eqnarray*}
			\dfrac{1}{8} [w_k]_{\left((-2^{-2},0)\times B_{1/2}\right)}^{1+\frac\alpha2,\,2+\alpha} < \mathfrak{A} + \mathfrak{B} &\le& \frac{\left|\partial_t w_k(t_k,x_k)
				-\partial_t w_k(s_k,y_k)\right|}
			{\rho_k^\alpha}
			\\
			&&+
			\frac{\left| D_x^2 w_k(t_k,x_k)- D_x^2 w_k(s_k,y_k)\right|}
			{\rho_k^{\alpha}}
			\\
			&&+
			\frac{\left|\nabla_x w_k(t_k,x_k)
				-\nabla_x w_k(s_k,x_k)\right|}
			{\rho_k^{\,1+\alpha}}.
		\end{eqnarray*}
		Next, if we suppose that $\mathfrak{C} \ge \mathfrak{A} + \mathfrak{B}$, then we choose $x_k=y_k$ and get by \eqref{fine}
		\begin{eqnarray*}
			\dfrac{1}{8} [w_k]_{\left((-2^{-2},0)\times B_{1/2}\right)}^{1+\frac\alpha2,\,2+\alpha} < \mathfrak{C} &=& \frac{\left|\nabla_x w_k(t_k,x_k)
				-\nabla_x w_k(s_k,x_k)\right|}
			{\rho_k^{\,1+\alpha}} \\
			&\le& \frac{\left|\partial_t w_k(t_k,x_k)
				-\partial_t w_k(s_k,y_k)\right|}
			{\rho_k^\alpha}
			\\
			&&+
			\frac{\left| D_x^2 w_k(t_k,x_k)- D_x^2 w_k(s_k,y_k)\right|}
			{\rho_k^{\alpha}}
			\\
			&&+
			\frac{\left|\nabla_x w_k(t_k,x_k)
				-\nabla_x w_k(s_k,x_k)\right|}
			{\rho_k^{\,1+\alpha}}.
		\end{eqnarray*}
		In any case the claim is proved. Therefore, by combining \eqref{claim1} and \eqref{eq:contradiction} we have
	\begin{eqnarray*}
		\mathrm{C}[w_k]^{(1+\frac{\alpha}{2},\,2+\alpha)}_{\bigl((-2^{-2},0)\times B_{1/2}\bigr)}
			&<&
			2\frac{\|\partial_t w_k\|_{L^\infty((-2^{-2},0)\times B_{1/2})}}{\rho_k^\alpha}
			+
			2\frac{\|D^2_xw_k\|_{L^\infty((-2^{-2},0)\times B_{1/2})}}
			{\rho_k^{\alpha}} \nonumber \\
			&& + 2\frac{\|\nabla_xw_k\|_{L^\infty((-2^{-2},0)\times B_{1/2})}}{\rho_k^{1+\alpha}}  \nonumber\\
			&\leq& \frac{1}{k}\left(\frac{2}{\rho_k^\alpha} +\frac{1}{\rho_k^{1+\alpha}}\right) [w_k]^{(1+\alpha/2,\,2+\alpha)}_{
				\bigl((-2^{-2},0)\times B_{1/2}\bigr)},
	\end{eqnarray*}
	where $\mathrm{C}>$ is a constant independent of $k$. Hence, we finally obtain since
		\[ \mathrm{C} k <
		\frac{1}{\rho_k^{\alpha}}+\frac{1}{\rho_k^{1+\alpha}}\longrightarrow\infty.
		\]
	we have $\rho_k\to 0$ as $k\longrightarrow\infty$. Set
	\begin{equation}
		\begin{aligned}
			\mathrm{M}_k:=[w_k]^{(1+\alpha/2,\,2+\alpha)}_{
				\bigl((-1,0)\times \RR^N\bigr)} \quad \text{ and } \quad  v_k(t,x):=\frac{w_k(t_k+\rho_k^2 t,x_k+\rho_k x)-p_k(t,x)}{\rho_k^{2+\alpha}\mathrm{M}_k}
		\end{aligned}
	\end{equation}
	where \(p_k(t,x)\) is a polynomial in \(t\) of degree at most \(1\), plus a
	polynomial in \(x\) of degree at most \(2\), such that
	\[
	v_k(0,0)=\nabla_x v_k(0,0)=D_x^2 v_k(0,0)=\partial_t v_k(0,0)=0.
	\]
	First, notice that this function has a bounded
	\((1+\alpha/2,2+\alpha)\)-seminorm:
	\begin{equation}\label{eq:uniform}
		[v_k]^{(1+\alpha/2,\,2+\alpha)}
		_{\left(\left(-\frac{1}{2}\rho_k^{-2},0\right)\times\mathbb{R}^N\right)}
		\leq 1.
	\end{equation}
	Indeed, this follows directly from the scaling of the seminorm, together with the fact that the seminorm of the polynomial
	\(p_k\) is zero. Seminorm of $p_k$ is zero because of \eqref{eq:seminorm}.
	\par
	Denoting $-L_k v=-\lap v + \rho_k^{2(1-s)}\flap v$, we claim that for every fixed $\tau\in(-1,0)$ and $h\in B_1$, we have
	\[
	\left|(\partial_t- L_k)
	\left(v_k(t+\tau,x+h)-v_k(t,x)\right)\right|
	\leq \mathrm{C}(N)/k\to 0,
	\]
	and hence
	\[
	\left|(\partial_t- L_k)
	\left(v_k(t+\tau,x+h)-v_k(t,x)\right)\right|
	\longrightarrow 0
	\quad\text{uniformly in}\quad
	\left(-\frac12\rho_k^{-2s},0\right)
	\times B_{\frac12\rho_k^{-1}-h}
	\]
	as $k\to0$. Indeed, first observe that 
	$(\partial_t-\lap)(p_k(t+\tau,x+h)-p_k(t,x)) =0$ as \(p_k(t,x)\) is a polynomial in \(t\) of degree at most \(1\), plus a
	polynomial in \(x\) of degree at most \(2\). Now observe that $(p_k(t+\tau,x+h)-p_k(t,x))$ is a polynomial in \(t\) of degree \(0\), plus a
	polynomial in \(x\) of degree at most \(1\). Thus
	\begin{equation}\label{eq:nonlocalpoly}
		\begin{aligned}
			(-\Delta)^s(p_k(t+\tau,x+h)-p_k(t,x))=0.
		\end{aligned}
	\end{equation}
	Thus
	\begin{equation}
		\begin{aligned}
			&|(\partial_t- L_k)
			\left(v_k(t+\tau,x+h)-v_k(t,x)\right)|
			\\
			&=\frac{1}{\rho_k^\alpha \mathrm{M}_k}|f_k(t_k+\rho_k^2(t+\tau),x_k+\rho_k(x+h))-f_k(t_k+\rho_k^2 t,x_k+\rho_k x)|
			\\
			&\leq \frac{|\rho_k^2\tau|^{\alpha/2}+|\rho_k h|^{\alpha}}{\rho_k^\alpha \mathrm{M}_k} [f_k]_{C^{\frac\alpha2,\alpha}_{t,x}\bigl((-1,0)\times B_1\bigr)}\leq \frac{\mathrm{C}(N)}{k}\to 0
		\end{aligned}
	\end{equation}
	where we have used \eqref{eq:contradiction}. We now define the following points in the set $[-1,0]\times \overline{B_1}$:
	\[
	\xi_k
	:=
	\left(
	\frac{s_k-t_k}{\rho_k^{2}},
	\frac{y_k-x_k}{\rho_k}
	\right),
	\quad \text{and} \quad 	\xi_k^{(1)}
	:=
	\left(
	\frac{s_k-t_k}{\rho_k^{2}},
	0
	\right).
	\]
	Notice that
	\[
	\partial_t v_k(\xi_k)
	=
	\frac{\partial_t w_k(s_k,y_k)-\partial_t w_k(t_k,x_k)}
	{\rho_k^\alpha \mathrm{M}_k},
	\]
	
	\[
	D_x^2 v_k(\xi_k)
	=
	\frac{D_x^2 w_k(s_k,y_k)-D_x^2 w_k(t_k,x_k)}
	{\rho_k^{\alpha}\mathrm{M}_k},
	\]
	and
	\[
	\nabla_x v_k(\xi_k^{(1)})
	=
	\frac{\nabla_x w_k(s_k,x_k)-\nabla_x w_k(t_k,x_k)}
	{\rho_k^{1+\alpha}\mathrm{M}_k}.
	\]
	Thus, combining \eqref{claim1} with \eqref{eq:contradiction}, we obtain
	\begin{equation}\label{eq:degenracy}
		\begin{aligned}
			|\partial_t v_k(\xi_k)|
			+
			|D_x^2v_k(\xi_k)|
			+
			|\nabla_xv_k(\xi_k^{(1)})|
			>\frac{\delta}{8}.
		\end{aligned}
	\end{equation}
	Notice that, up to passing to a subsequence, we may assume that
	\[
	\xi_k\longrightarrow \xi
	\quad\text{for some}\quad \xi\in[-1,0]\times\overline{B_1},
	\]
	so do $\xi_k^{(1)}.$ 
	\par
	We have a uniform bound on the seminorm of $v_k$ by \eqref{eq:uniform}. Thus, up to a subsequence, \(v_k\) converges to a function \(v\) in
	\(C_t^1\) and \(C_x^2\) locally uniformly on compact subsets of
	\((-\infty,0]\times\mathbb{R}^N\). Indeed, the Hölder seminorms $[v_k]_{C_t^{1+\alpha/2}
		\left((-\frac{1}{2}\rho_k^{-2},0)\times\mathbb{R}^N\right)}$ and $[v_k]_{C_x^{2+\alpha}
		\left((-\frac{1}{2}\rho_k^{-2},0)\times\mathbb{R}^N\right)}$
	are uniformly bounded with respect to \(k\), while the corresponding
	domains expand to \((-\infty,0]\times\mathbb{R}^N\). By a standard
	compactness argument, we may therefore assume that $v_k\longrightarrow v$
	locally in \(C_t^1\) and \(C_x^2\) on
	\((-\infty,0]\times\mathbb{R}^N\). Moreover,
	\begin{equation}
		\label{eq:bdcond}
		v(0,0)=\nabla_x v(0,0)=D_x^2 v(0,0)=\partial_t v(0,0)=0,
	\end{equation}
	and, by lower semicontinuity of the corresponding seminorms,
	\[
	[v]_{C^{1+\alpha/2,\,2+\alpha}_{t,x}
		\left((-\infty,0)\times\mathbb{R}^N\right)}
	\leq 1.
	\]
	Finally, from \eqref{claim1}, together with the strong
	convergence in \(C_{t,x}^{1,2}\), implies that the limit function
	\(v\) cannot be constant.
	From now on, we consider the functions
	\[
	v_k(t+\tau,x+h)-v_k(t,x)
	\]
	for fixed \(\tau\in(-1,0)\) and \(h\in B_1\). We aim to obtain an
	upper bound for
	\[
	\left|v_k(t+\tau,x+h)-v_k(t,x)\right|,
	\]
	for $t\in\left(-\frac12\rho_k^{-2}-\tau,0\right],$ $x\in\mathbb{R}^N.$
	By the fundamental theorem of
	calculus,
	\[
	\begin{aligned}
		\left|v_k(t+\tau,x+h)-v_k(t,x)\right|
		&\leq |\tau|
		\sup_{\substack{t'\in(t+\tau,0)\\
				x'\in B_{|x|+|h|}}}
		|\partial_t v_k(t',x')| 
		+|h|
		\sup_{\substack{t'\in(t+\tau,0)\\
				x'\in B_{|x|+|h|}}}
		|\nabla_x v_k(t',x')|.
	\end{aligned}
	\]
	We first estimate the spatial gradient. Since
	\(\nabla_x v_k(0,0)=0\), we have
	\[
	\begin{aligned}
		\sup_{\substack{t'\in(t+\tau,0)\\
				x'\in B_{|x|+|h|}}}
		|\nabla_xv_k(t',x')|
		&\leq
		\sup_{\substack{t'\in(t+\tau,0)\\
				x'\in B_{|x|+|h|}}}
		|\nabla_xv_k(t',x')-\nabla_xv_k(0,x')| +
		\sup_{x'\in B_{|x|+|h|}}
		|\nabla_xv_k(0,x')| .
	\end{aligned}
	\]
	Using the \(C_t^{1+\alpha/2}\) and \(C_x^{2+\alpha}\) estimates, together
	with the normalization at the origin, we obtain
	\[
	\begin{aligned}
		\sup_{\substack{t'\in(t+\tau,0)\\
				x'\in B_{|x|+|h|}}}
		|\nabla_xv_k(t',x')|
		&\leq
		\mathrm{C}|t|^{\frac{1+\alpha}{2}}
		+
		\mathrm{C}|x|^{1+\alpha}.
	\end{aligned}
	\]
	Similarly, we obtain
	\[
	\sup_{\substack{t'\in(t+\tau,0)\\
			x'\in B_{|x|+|h|}}}
	|\partial_t v_k(t',x')|
	\leq
	\mathrm{C}|t|^\frac{\alpha}{2}+C|x|^\alpha.
	\]
	Consequently,
	\begin{equation}\label{eq:polygrowth}
		\begin{aligned}
			\left|v_k(t+\tau,x+h)-v_k(t,x)\right|
			&\leq \mathrm{C}\Big(
			|x|^\alpha
			+|x|^{1+\alpha}
			+|t|^\frac{\alpha}{2}
			+|t|^{\frac{1+\alpha}{2}}
			\Big)
			\\
			& \leq \mathrm{C}(|x|^{1+\alpha}+|t|^\frac{1+\alpha}{2}).
		\end{aligned}
	\end{equation}
	Here \(\mathrm{C}>0\) is independent of \(k\). We emphasize that the above
	estimate is valid for
	\[
	t\in\left(-\frac12\rho_k^{-2}-\tau,0\right),
	\quad x\in\mathbb{R}^N.
	\]
	In this case, since $\alpha <2s-1$, we may observe that $\mathfrak{u}(t,x) = v_k(t+\tau,x+h)-v_k(t,x)$ satisfies the assumptions of Lemma \ref{lem:convergence} for the exponent $1+\alpha$. Thus, we deduce that 
	\begin{equation}
		\begin{aligned}
			(\partial_t -\lap)\big(v(t+\tau,x+h)-v(t,x)\big)=0 \quad  \text{ in} \quad  \mathfrak{I}\times \mathcal{K}.
		\end{aligned}
	\end{equation}
	Using the arbitrariness of $\mathfrak{I}\times \mathcal{K}$ we have that
	\begin{equation}
		\begin{aligned}
			(\partial_t -\lap)\big(v(t+\tau,x+h)-v(t,x)\big)=0 \quad  \text{in} \quad (-\infty,0]\times \RR^N.
		\end{aligned}
	\end{equation}
	Now, recalling again that $1+\alpha <2$, by \eqref{eq:polygrowth} and the Liouville-type theorem in the whole	space (see Lemma \ref{lem:Liouvelli}), we conclude that, for every fixed	$\tau\in(-1,0)$ and $h\in B_1$,
		\[v(t+\tau,x+h)-v(t,x),\]
	is a polynomial in $x$ of degree at most $1$. Consequently, $v$ is a polynomial in $x$ of degree at most $2$ and in $t$ of degree at most $1$. By \eqref{eq:bdcond}, all the coefficients of this polynomial vanish.
	Hence
	\(
	v\equiv0.
	\)
	This contradicts the non-degeneracy condition \eqref{eq:degenracy}, which
	remains valid in the limit. Therefore, the desired contradiction is
	obtained.
\end{proof}
Using this apriori estimate we now prove the main result of this section.

\begin{proof}[\bf Proof of Theorem \ref{thm:interiorSchauder}]
We will prove first the smooth case; the general case follows by a standard approximation argument, which will discussed later in the step 2. First set $-L=-\Delta+(-\Delta)^s.$
	\par
	\medskip \noindent
	\underline{\it Step 1: The smooth compactly supported case.}
	Let $w\in C_c^\infty((-\infty,0]\times\mathbb R^N)$ satisfy
		$$
        \partial_t w-Lw=f \quad \mbox{in }\quad  (-1,0)\times B_1.
        $$
	Choose $\eta\in C_c^\infty(B_2)$, independent of $t$, such that $0\le \eta \le 1$, with $\eta\equiv1$ on $B_{3/2}$ and set
		$$v:=\eta w.$$
	Then, $v\in C_c^\infty((-\infty,0]\times\mathbb R^N)$ and, since
	$\eta\equiv1$ on $B_1$, one has
		$$\partial_t v-Lv =	f + (-\Delta)^s\big((\eta-1)w\big)\quad\text{in }\quad (-1,0)\times B_1.$$
    In order to simplify the notation, let us denote
        $$R_\eta w(t,x) \coloneqq (-\Delta)^s \big((\eta(x)-1)w(t,x)\big).$$
    For $x\in B_1$, the integral representation of the fractional Laplacian gives
	$$R_\eta w(t,x) = \mathrm{c}_{N,s}\int_{\mathbb R^N\setminus B_{3/2}} \frac{(1-\eta(y))w(t,y)} {|x-y|^{N+2s}}\,dy.$$
	This integral is absolutely convergent, since $|x-y|\geq1/2$ on its domain of integration. We claim that
    	\begin{equation}\label{eq:cutoff-holder}
    		\|R_\eta w\|_{C^{\frac\alpha2,\alpha}((-1,0)\times B_1)}
    		\leq
    		\mathrm{C}\|w\|_{C^{\frac\alpha2,\alpha}((-1,0)\times\mathbb R^N)}.
    	\end{equation}
	Indeed, writing $\mathrm{M}_0=\|w\|_{L^\infty((-1,0)\times\mathbb R^N)}$, and $\displaystyle \mathrm{H}_t=\sup_{y\in\mathbb R^N}[w(\cdot,y)]_{C^{\frac\alpha2}((-1,0))}$, we obtain
	\begin{eqnarray*}
		|R_\eta w(t,x)| &\leq& \mathrm{c}_{N,s}\mathrm{M}_0\int_{|z|\geq1/2}|z|^{-N-2s}\,dz\\
		&=&\mathrm{c}_{N,s}|\mathbb S^{N-1}|\mathrm{M}_0\int_{1/2}^{\infty}r^{-1-2s}\,dr \leq \mathrm{C}\mathrm{M}_0.
	\end{eqnarray*}
    Moreover, differentiation under the integral sign is justified by the separation of $B_1$ from $\mathbb R^N\setminus B_{3/2}$, and yields
	\begin{eqnarray*}
		|\nabla_x R_\eta w(t,x)| &\leq& \mathrm{c}_{N,s}(N+2s)\mathrm{M}_0\int_{|z|\geq1/2}|z|^{-N-2s-1}\,dz\\
		&=& \mathrm{c}_{N,s}(N+2s)|\mathbb S^{N-1}|\mathrm{M}_0 \int_{1/2}^{\infty}r^{-2-2s}\,dr
		\leq \mathrm{C}\mathrm{M}_0.
	\end{eqnarray*}
	Hence, for $x,x'\in B_1$, $|R_\eta w(t,x)-R_\eta w(t,x')| \leq \mathrm{C}\mathrm{M}_0|x-x'|$, and therefore, since $0<\alpha<1$,
	$$\sup_{t\in (-1,0)} [R_\eta w(t,\cdot)]_{C^\alpha(B_1)} \leq \mathrm{C}\mathrm{M}_0.$$
	Similarly, for $t,t'\in (-1,0)$ and $x\in B_1$,
	   $$|R_\eta w(t,x)-R_\eta w(t',x)| \leq \mathrm{c}_{N,s}\int_{\mathbb R^N\setminus B_{3/2}} \frac{|w(t,y)-w(t',y)|} {|x-y|^{N+2s}}\,dy \leq \mathrm{C}\mathrm{H}_t|t-t'|^{\alpha/2}.$$
	Combining these estimates proves $\|R_\eta w\|_{C^{\frac\alpha2,\alpha}((-1,0)\times B_1)} \leq \mathrm{C}(\mathrm{M}_0+\mathrm{H}_t),$ and hence \eqref{eq:cutoff-holder}.
    
	Provided that $0<\alpha<2s-1$, we may apply Lemma \ref{lem:blowup} to $v$. Combined with \eqref{eq:cutoff-holder}, this gives, for every $\delta>0$,
	\begin{equation}\label{eq:step1}
		\begin{aligned}
			[v]^{1+\alpha/2,2+\alpha}_{(-2^{-2},0)\times B_{1/2}} \leq& \delta [v]^{1+\alpha/2,2+\alpha}_{(-1,0)\times B_2}+\mathrm{C}_\delta\Bigl(\|v\|_{C^{1,2}_{t,x}((-1,0)\times B_1)}+[f+R_\eta w]_{C^{\alpha/2,\alpha}((-1,0)\times B_1)}\Bigr)\\
			\leq{}& \delta [v]^{1+\alpha/2,2+\alpha}_{(-1,0)\times B_2}\\
			&+\mathrm{C}_\delta\Bigl( \|v\|_{C^{1,2}_{t,x}((-1,0)\times B_1)} +[f]_{C^{\alpha/2,\alpha}((-1,0)\times B_1)} +\|w\|_{C^{\alpha/2,\alpha}((-1,0)\times\mathbb R^N)}
			\Bigr).
		\end{aligned}
	\end{equation}
	Because $\eta\equiv1$ on $B_1$, one may ensures
	   $$[v]^{1+\alpha/2,2+\alpha}_{(-2^{-2},0)\times B_{1/2}} = [w]^{1+\alpha/2,2+\alpha}_{(-2^{-2},0)\times B_{1/2}} \quad \mbox{and}  \quad \|v\|_{C^{1,2}_{t,x}((-1,0)\times B_1)} = \|w\|_{C^{1,2}_{t,x}((-1,0)\times B_1)}.$$
	The product estimate \eqref{eq:product}, applied on the larger cylinder, yields
	\begin{equation}\label{eq:etaw}
		[\eta w]^{1+\alpha/2,2+\alpha}_{(-1,0)\times B_2}\leq \mathrm{C}\Bigl( \|\eta\|_{C^{2+\alpha}(B_2)}\|w\|_{C^{1,2}_{t,x}((-1,0)\times B_2)}+\|\eta\|_{C^2(B_2)} [w]^{1+\alpha/2,2+\alpha}_{(-1,0)\times B_2}\Bigr).
	\end{equation}
	Moreover, by \eqref{eq:interpolation}, for every $\kappa>0$,
	\begin{equation}\label{eq:w}
		\|w\|_{C^{1,2}_{t,x}((-1,0)\times B_2)}
		\leq
		\kappa
		[w]^{1+\alpha/2,2+\alpha}_{(-1,0)\times B_2}
		+\mathrm{C}_\kappa
		\|w\|_{L^\infty((-1,0)\times B_2)}.
	\end{equation}
	
	Next, for simplicity, set $A=[f]_{C^{\alpha/2,\alpha}((-1,0)\times B_1)}+\|w\|_{C^{\alpha/2,\alpha}((-1,0)\times\mathbb R^N)}$. Since $\eta$ is fixed and $\|w\|_{L^\infty((-1,0)\times B_2)}\leq A$,
	combining \eqref{eq:step1}--\eqref{eq:w} gives
	   $$[w]^{1+\alpha/2,2+\alpha}_{(-2^{-2},0)\times B_{1/2}} \leq\Bigl(\mathrm{C}_\eta\delta + (\mathrm{C}_\eta\delta+\mathrm{C}_\delta)\kappa\Bigr)	[w]^{1+\alpha/2,2+\alpha}_{(-1,0)\times B_2} + \Bigl((\mathrm{C}_\eta\delta+\mathrm{C}_\delta)\mathrm{C}_\kappa + \mathrm{C}_\delta\Bigr)A.$$
	Given $\varepsilon>0$, first choose $\delta>0$ such that $\mathrm{C}_\eta\delta\leq\varepsilon/2$, and then choose $\kappa>0$ such that $(\mathrm{C}_\eta\delta+\mathrm{C}_\delta)\kappa\leq\varepsilon/2$. Consequently,
	\begin{equation}\label{eq:step2}
		\begin{aligned}
			[w]^{1+\alpha/2,2+\alpha}_{(-2^{-2},0)\times B_{1/2}}
			\leq{}&
			\varepsilon
			[w]^{1+\alpha/2,2+\alpha}_{(-1,0)\times B_2}\\
			&+\mathrm{C}_\varepsilon\Bigl(
			[f]_{C^{\alpha/2,\alpha}((-1,0)\times B_1)}
			+\|w\|_{C^{\alpha/2,\alpha}
				((-1,0)\times\mathbb R^N)}
			\Bigr).
		\end{aligned}
	\end{equation}
	Since \eqref{eq:step2} holds for every $\epsilon>0$, standard argument (see, for example, \cite{Sim97}) yields
	\begin{equation}\label{eq:step3}
		[w]^{1+\alpha/2,2+\alpha}_{\left((-2^{-2},0)\times B_{1/2}\right)}
		\leq
		\mathrm{C}\Bigl(
		[f]_{C^{\alpha/2,\alpha}\left((-1,0)\times B_1\right)}
		+
		\|w\|_{C^{\alpha/2,\alpha}\left((-1,0)\times\mathbb R^N\right)}
		\Bigr).
	\end{equation}
	Adding the lower-order term via interpolation gives
	\[
	\|w\|^{1+\alpha/2,2+\alpha}_{\left((-2^{-2},0)\times B_{1/2}\right)}
	\leq
	\mathrm{C}\Bigl(
	\|f\|_{C_{t,x}^{\alpha/2,\alpha}\left((-1,0)\times B_1\right)}
	+
	\|w\|_{C^{\alpha/2,\alpha}\left((-1,0)\times\mathbb R^N\right)}
	\Bigr).
	\]
	Equivalently, we have
	\begin{equation}\label{eq:step4}
    \begin{aligned}
        		\sup_{x\in B_{1/2}}\|w\|_{C^{1+\alpha/2}_t((-2^{-2},0))}
&+\sup_{t\in(-2^{-2},0)}\|w\|_{C^{2+\alpha}_x(B_{1/2})}		
        \\
        &\leq
		\mathrm{C}\Bigl(		\|f\|_{C^{\alpha/2,\alpha}\left((-1,0)\times B_1\right)}
		+		\|w\|_{C^{\alpha/2,\alpha}\left((-1,0)\times\mathbb R^N\right)}
		\Bigr).
    \end{aligned}
	\end{equation}
	A covering argument replaces the time interval $(-2^{-2},0)$ on the left
	by $(-1/2,0)$.
    \par
	\medskip \noindent
	\underline{\it Step 2: Approximation for weak solutions.}
	For a general weak solution $u\in C^{\alpha/2,\alpha}_{t,x}((-1,0)\times\mathbb R^N)$,
	let $\eta_\varepsilon$ be a standard mollifier in $(t,x)$ and set
	$u_\varepsilon:=u*\eta_\varepsilon$, $f_\varepsilon:=f*\eta_\varepsilon$.
	Since $L$ is translation invariant,
	\[
	L(u*\eta_\varepsilon)=(Lu)*\eta_\varepsilon,
	\]
	which implies
	\[
	(\partial_t-L)(u_\varepsilon)=f_\varepsilon
	\quad\text{in} \quad (-1+\varepsilon,-\varepsilon)\times B_{1-\varepsilon}.
	\]
	Moreover,
	\[
	\|u_\varepsilon\|_{C^{\alpha/2,\alpha}}
	\leq
	\|u\|_{C^{\alpha/2,\alpha}},
	\quad \text{and} \quad 
	\|f_\varepsilon\|_{C^{\alpha/2,\alpha}}
	\leq
	\|f\|_{C^{\alpha/2,\alpha}}.
	\]
	Apply \eqref{eq:step4} to $u_\varepsilon$ on
	$(-1+\varepsilon,-\varepsilon)\times B_{1-\varepsilon}$ and let
	$\varepsilon\downarrow0$. By Arzel\`a--Ascoli, a subsequence of
	$u_\varepsilon$ converges locally uniformly in
	$C^{1+\alpha/2}_t\cap C^{2+\alpha}_x$ to some function $\tilde u$.
	Since $u_\varepsilon\to u$ in $L^1_{\rm loc}$ and the equation is linear,
	$\tilde u=u$ on $(-1,0)\times B_1$. Passing to the limit in
	\eqref{eq:step4} gives the claimed estimate for $u$.
\end{proof}
\begin{remark}\label{rem:stable}
Theorem \ref{thm:interiorSchauder} remains valid if the operator \(L=\Delta-(-\Delta)^s\) is replaced by the more general operator \(L=\Delta-\mathfrak{L}\), where \(\mathfrak{L}\) is defined in \eqref{eq:stableop}.
\end{remark}

To prove this extension, we first observe that the estimate in \eqref{eq:nonlocalpoly} remains valid with \(\mathfrak{L}\) in place of \((-\Delta)^s\). We next set \(\Phi:=\eta w-w\) and show that
\[
[\mathfrak{L}\Phi]_{C^{\alpha/2,\alpha}_{t,x}
((-1,0)\times B_1)}
\leq
\mathrm{C}\|w\|_{C^{\alpha/2,\alpha}_{t,x}
((-1,0)\times\mathbb{R}^N)},
\]
where \(\mathrm{C}>0\) depends only on \(N,s,\alpha\), the cutoff function \(\eta\), the domain \(\Omega\), and the ellipticity constants. Indeed, let \((t,x),(t',x')\in(-1,0)\times B_1\). Since \(\Phi\equiv0\) in \((-1,0)\times B_1\), the definition of \(\mathfrak{L}\) gives
\begin{equation}\label{eq:stable}
    \begin{aligned}
        &|\mathfrak{L}\Phi(t,x)-\mathfrak{L}\Phi(t',x')|\\
&\quad\leq
\mathrm{C}\int_{\mathbb{S}^{N-1}}\int_{1/2}^{\infty}
\frac{
|\Phi(t,x+r\theta)-\Phi(t',x'+r\theta)|
}{
r^{1+2s}
}\,dr\,d\mu(\theta)\\
&\quad\leq
\mathrm{C}[\Phi]_{C^{\alpha/2,\alpha}_{t,x}
((-1,0)\times\mathbb{R}^N)}
\left(|t-t'|^{\alpha/2}+|x-x'|^\alpha\right)
\int_{\mathbb{S}^{N-1}}\int_{1/2}^{\infty}
\frac{dr}{r^{1+2s}}\,d\mu(\theta).
    \end{aligned}
\end{equation}
The last integral is finite by the upper ellipticity bound on \(\mu\). Consequently,
\[
[\mathfrak{L}\Phi]_{C^{\alpha/2,\alpha}_{t,x}
((-1,0)\times B_1)}
\leq
\mathrm{C}[\Phi]_{C^{\alpha/2,\alpha}_{t,x}
((-1,0)\times\mathbb{R}^N)}
\leq
\mathrm{C}\|w\|_{C^{\alpha/2,\alpha}_{t,x}
((-1,0)\times\mathbb{R}^N)}.
\]
Finally, using \eqref{eq:etaw}, we obtain an equation for \(w\) analogous to \eqref{eq:w}, with \(\mathfrak{L}\) replacing \((-\Delta)^s\). The rest of the proof of this section follows verbatim.

\section{Interior regularity for the bounded data}

The argument in this section proceeds along the same lines as in Section \ref{sec:intSchauder}.
\begin{lemma}\label{lem:boundedScha}
    Let $s\in(1/2,1)$, $0<\epsilon<1$ and let $-Lv=-\lap v + \flap v$. Assume that $v\in C_c^\infty((-\infty,0]\times\mathbb{R}^N)$
satisfies $\partial_tv-Lv=f$ in $(-1,0)\times B_1,$
where $f\in L^\infty((-1,0)\times B_1).$
Then, for every $\delta>0$, we have
\begin{equation}
\begin{aligned}
[v]_{(-2^{-2},0)\times B_{1/2}}^{1-\frac{\epsilon}{2},\,2-\epsilon}
\leq{}&
\delta
[v]_{(-1,0)\times\mathbb{R}^N}^{1-\frac{\epsilon}{2},\,2-\epsilon}
+\mathrm{C}(\|v\|_{C^{0,1}_{t,x}((-1,0)\times B_1)}
+\|f\|_{L^\infty((-1,0)\times B_1)}),
\end{aligned}
\end{equation}
where $\mathrm{C}>0$ depends only on $\delta$, $N$, $s$, and $\epsilon$. 
\end{lemma}
\begin{proof}
Suppose, for contradiction, the assumption fails. Then  for each $k\in\mathbb{N}$ there will functions
$w_k\in C_c^\infty((-\infty,0]\times\mathbb{R}^N)$,
$f_k\in L^\infty((-1,0)\times B_1)$, satisfying $\partial_t w_k-L w_k=f_k$ in $(-1,0)\times B_1$
and
\begin{equation}\label{eq:contra}
\begin{aligned}
[w_k]_{(-2^{-2},0)\times B_{1/2}}^{1-\frac{\epsilon}{2},\,2-\epsilon}
>
\delta
[w_k]_{(-1,0)\times\mathbb{R}^N}^{1-\frac{\epsilon}{2},\,2-\epsilon}
+
k(\|w_k\|_{C^{0,1}_{t,x}((-1,0)\times B_1)}
+
\|f_k\|_{L^\infty((-1,0)\times B_1)}).
\end{aligned}
\end{equation}
By definition of the seminorm, we can choose $x_k,y_k\in B_{1/2}$ and $t_k,s_k\in(-2^{-2},0)$ such that
\begin{equation*}
\begin{aligned}
\frac{1}{2}
[w_k]_{(-2^{-2},0)\times B_{1/2}}^{1-\frac{\epsilon}{2},\,2-\epsilon}
<&\,
\frac{|w_k(t_k,x_k)-w_k(s_k,x_k)|}
{|t_k-s_k|^{1-\frac{\epsilon}{2}}}
+
\frac{|\nabla_x w_k(t_k,x_k)-\nabla_x w_k(s_k,y_k)|}
{|t_k-s_k|^{\frac{1-\epsilon}{2}}
+|x_k-y_k|^{1-\epsilon}}.
\end{aligned}
\end{equation*}
Define
    \begin{equation*}
    \rho_k:=|t_k-s_k|^{\frac{1}{2}}+|x_k-y_k|.
    \end{equation*}, and, for a possibly redefining $y_k$
(as in the proof of Lemma \ref{lem:blowup}), we obtain
\begin{equation}
\begin{aligned}
\chi(N)
[w_k]_{(-2^{-2},0)\times B_{1/2}}^{1-\frac{\epsilon}{2},\,2-\epsilon}
<&\,
\frac{|w_k(t_k,x_k)-w_k(s_k,x_k)|}
{\rho_k^{2-\epsilon}}+
\frac{|\nabla_x w_k(t_k,x_k)-\nabla_x w_k(s_k,y_k)|}
{\rho_k^{1-\epsilon}},
\end{aligned}
\end{equation}
which implies that $\rho_k\to 0$ as $k \to \infty.$
\\
After interchanging \(t_k\) and \(s_k\), if necessary, we may assume that \(t_k\ge s_k\). Set
\begin{equation*}
\mathrm{M}_k:= [w_k]_{(-1,0)\times\mathbb{R}^N}^{1-\frac{\epsilon}{2},\,2-\epsilon} ,\quad \text{and} \quad 
v_k(t,x)
:=
\frac{
w_k(t_k+\rho_k^{2}t,x_k+\rho_kx)-p_k(x)
}{
\rho_k^{2-\epsilon}
\mathrm{M}_k
},
\end{equation*}
where $p_k(x)$ is a polynomial in $x$ of degree at most $1$ chosen so that $v_k(0,0)=D_x v_k(0,0)=0.$
By the scaling property of the seminorm (see \eqref{eq:scaling}), $v_k$ satisfies
\begin{equation}\label{eq:uniform1}
[v_k]_{(-\frac{1}{2}\rho_k^{-2},0)\times\mathbb{R}^N}^{1-\frac{\epsilon}{2},\,2-\epsilon}
\leq 1.
\end{equation}
Set $-L_ku=-\lap u + \rho_k^{2(1-s)}\flap u.$ We claim that 
\begin{equation}
\left|
(\partial_t-L_k)
\big(
v_k(t+\tau,x+h)-v_k(t,x)
\big)
\right|
\longrightarrow 0
\end{equation}
for every fixed $\tau\in(-1,0)$ and $h\in B_1$
uniformly on $\left(-\frac{1}{2}\rho_k^{-2},0\right)
\times
B_{\frac{1}{2}\rho_k^{-1}-h}.$
Indeed, since \(p_k\) has degree at most \(1\), we have $(\partial_t - L_k)(p_k(t+\tau,x+h)-p_k(t,x))=0.$  Therefore
\begin{equation*}
\begin{aligned}
&\left|
(\partial_t-L_k)
\big(
v_k(t+\tau,x+h)-v_k(t,x)
\big)
\right|
\\
&=
\frac{\rho_k^\epsilon}{
[w_k]_{(-1,0)\times\mathbb{R}^N}^{1-\frac{\epsilon}{2},\,2-\epsilon}
}
\times
\left|
f_k(t_k+\rho_k^{2}(t+\tau),x_k+\rho_k(x+h))
-
f_k(t_k+\rho_k^{2}t,x_k+\rho_kx)
\right|
\\
&\hspace{4.5cm}\leq
\frac{
2\rho_k^\epsilon
\|f_k\|_{L^\infty((-1,0)\times B_1)}
}{
[w_k]_{(-1,0)\times\mathbb{R}^N}^{1-\frac{\epsilon}{2},\,2-\epsilon}
}\leq \frac{2\rho_k^\epsilon}{k}
\longrightarrow 0,
\end{aligned}
\end{equation*}
where the last inequality follows from \eqref{eq:contra}. We now define the following points in the set $[-1,0]\times \overline{B_1}$:
\[
\xi_k
:=
\left(
\frac{s_k-t_k}{\rho_k^{2}},
\frac{y_k-x_k}{\rho_k}
\right),
\quad \text{and} \quad 
\xi_k^{(1)}
:=
\left(
\frac{s_k-t_k}{\rho_k^{2}},
0
\right).
\]
Hence 
\begin{equation}
    \begin{aligned}
        \ v_k(\xi_k^{(1)})
&=
\frac{ w_k(s_k,x_k)- w_k(t_k,x_k)}
{\rho_k^{2-\epsilon}
[w_k]^{{1-\frac{\epsilon}{2},\,2-\epsilon}}_{(-1,0)\times\mathbb R^N}}
\\
\nabla_x v_k(\xi_k)
&=
\frac{\nabla_x w_k(s_k,y_k)-\nabla_x w_k(t_k,x_k)}
{\rho_k^{1-\epsilon}
[w_k]^{{1-\frac{\epsilon}{2},\,2-\epsilon}}_{(-1,0)\times\mathbb R^N)}}.
    \end{aligned}
\end{equation}
Consequently
\begin{equation}\label{eq:lowerbd}
|v_k(\xi_k^{(1)})|+|\nabla_xv_k(\xi_k)|
>
\chi(N)\delta.
\end{equation}
Notice that up to a subsequence, $\xi_k$ converges to some
$\xi\in[-1,0]\times \overline{B_1}$ and, consequently, \(\xi_k^{(1)}\) converges as well. We have  uniform bounds on the seminorms of $v_k$, see
\eqref{eq:uniform1}. Thus, after passing to a subsequence, \(v_k\) converges in
$C_t^\epsilon$ and $C_x^{1+\epsilon}$ to some function $v$ over
compact subsets of $(-\infty,0]\times\mathbb{R}^N$. Indeed, since
the Hölder seminorms $[v_k]_{C_t^{1-\frac{\epsilon}{2}}
\left(
(-\frac12\rho_k^{-2},0)\times\mathbb{R}^N
\right)}$
and $[v_k]_{C_x^{2-\epsilon}
\left(
(-\frac12\rho_k^{-2},0)\times\mathbb{R}^N
\right)}$
are uniformly bounded with respect to $k\in\mathbb{N}$, the claim follows while the corresponding domains
are expanding to $(-\infty,0]\times\mathbb{R}^N$. Hence, after passing to a subsequence, we obtain a limit function
$v$ defined in $(-\infty,0]\times\mathbb{R}^N$ such that $[v]_{(-\infty,0]\times\mathbb{R}^N}^{1-\frac{\epsilon}{2},\,2-\epsilon}
\leq 1$ and $v(0,0)=D_x v(0,0)=0.$ By \eqref{eq:lowerbd}, \(v\) is nonconstant. Fix \(\tau\in(-1,0)\) and \(h\in B_1\). We next establish the growth estimate of
\[
v_k(t+\tau,x+h)-v_k(t,x)
\]
depending on $t$ and $x$, such that $t\in
\left(-\frac12\rho_k^{-2}-\tau,0\right),
 x\in\mathbb{R}^N.$
Similar to \eqref{eq:polygrowth} we have
\begin{equation}
|v_k(t+\tau,x+h)-v_k(t,x)|
\leq
\mathrm{C}\left(
|x|^{1-\epsilon}
+
|t|^{\frac{1-\epsilon}{2}}
+1
\right).
\end{equation}
Observe that, since $s>1/2,$ we infer that $1-\epsilon<2s$ for any $\epsilon\in(0,1).$ Applying Lemma \ref{lem:convergence}, as in the proof of Lemma \ref{lem:blowup}, we find
\begin{equation}
(\partial_t-\Delta)
\big(v(t+\tau,x+h)-v(t,x)\big)
=0
\quad\text{in} \quad (-\infty,0)\times\mathbb{R}^N.
\end{equation}
Now we can use Lemma \ref{lem:Liouvelli} and \ref{lem:polyliouvelli} to get that $v\equiv 0.$
\end{proof}
Now we can prove the regularity estimate for bounded data.

\begin{proof}[\bf Proof of Theorem \ref{thm:Interiorbdddata}]
As in the proof of Theorem \ref{thm:interiorSchauder}, it suffices to prove the estimate for smooth $u$; the general case follows by the standard approximation argument given there. To this end, let $\eta\in C_c^\infty(B_2)$ be a cutoff function depending only on $x$, with $\eta\equiv 1$ in $B_{3/2}$ and $0\le\eta\le 1$ in $B_2$, and consider $w\in C_c^\infty\big((-\infty,0]\times\mathbb{R}^N\big)$ satisfying
\begin{equation*}
    \partial_t w - Lw = f \quad\text{in} \quad B_1.
\end{equation*}
Since $\eta w$ is smooth and compactly supported in $x$, Lemma \ref{lem:boundedScha} applies to $\eta w$ and gives 
\begin{equation*}
\begin{aligned}
[w]_{(-2^{-2},0)\times B_{1/2}}^{1-\frac{\epsilon}{2},\,2-\epsilon}
\leq{}&
\delta[\eta w]_{(-1,0)\times B_2}^{1-\frac{\epsilon}{2},\,2-\epsilon}
\\
&+
\mathrm{C}(\|w\|_{C^{0,1}_{t,x}((-1,0)\times B_1)}
+
\|f\|_{L^\infty((-1,0)\times B_1)}
+
\|(\partial_t-L)(\eta w-w)\|_{L^\infty((-1,0)\times B_1)}),
\end{aligned}
\end{equation*}
for any
$\delta>0$, and a constant
$\mathrm{C}(\delta,N,s,\epsilon).$
Since $v:=\eta w-w$ vanishes in $B_{3/2}$ thus the local part of the operator does not contribute in $B_1$. Hence
\begin{equation}\label{eq:3.37}
\begin{aligned}
\|(\partial_t-L)(\eta w-w)\|_{L^\infty((-1,0)\times B_1)}
&=
\|\flap(\eta w-w)\|_{L^\infty((-1,0)\times B_1)}
\\
&\leq
\mathrm{C}\|w\|_{L^\infty((-1,0)\times\mathbb{R}^N)}.
\end{aligned}
\end{equation}
To this end, first of all, we clearly have $\|v\|_{L^\infty((-1,0)\times\mathbb{R}^N)}
\leq
\|w\|_{L^\infty((-1,0)\times\mathbb{R}^N)}.$
Moreover,
\begin{equation}
\begin{aligned}
|\flap v(t,x)|
&\leq
\mathrm{C}\|\phi\|_{L^\infty((-1,0)\times\mathbb{R}^N)}
\iint_{(B_{3/2}\times B_{3/2}) ^c}\frac{1}{|x-y|^{N+2s}} \thinspace dx \; dy
\\
&\leq
\mathrm{C}\|\phi\|_{L^\infty((-1,0)\times\mathbb{R}^N)},
\end{aligned}
\end{equation}
where $\mathrm{C}>0$ depends only on $N$ and $s$. Combining the previous inequality \eqref{eq:3.37}, with $\|\eta w\|_{C^{0,1}_{t,x}((-1,0)\times B_2)}
\leq
\mathrm{C}\|w\|_{C^{0,1}_{t,x}((-1,0)\times B_2)}$
where $\mathrm{C}>0$ depends on the fixed cutoff $\eta$, we find that for any
$\delta>0$, there exists a constant
$\mathrm{C}=\mathrm{C}(\delta,N,s,\epsilon)$ such that
\begin{equation}\label{eq:3.38}
\begin{aligned}
[w]_{(-2^{-2},0)\times B_{1/2}}^{1-\frac{\epsilon}{2},\,2-\epsilon}
\leq{}&
\delta[w]_{(-1,0)\times B_2}^{1-\frac{\epsilon}{2},\,2-\epsilon}
+
\mathrm{C}(\|w\|_{C^{0,1}_{t,x}((-1,0)\times B_1)}
+
\|f\|_{L^\infty((-1,0)\times B_1)}
+
\|w\|_{L^\infty((-1,0)\times\mathbb{R}^N)}).
\end{aligned}
\end{equation}
By interpolation \eqref{eq:interpolation}, for every $\kappa>0$, there exists
$\mathrm{C}_\kappa(\kappa,N,s,\epsilon)$ such that
\[
\|w\|_{C^{0,1}_{t,x}((-1,0)\times B_1)}
\leq
\kappa
[w]_{(-1,0)\times B_1}^{1-\frac{\epsilon}{2},\,2-\epsilon}
+
\mathrm{C}_\kappa\|w\|_{L^\infty((-1,0)\times B_1)}.
\]
Let $\mathrm{C}$ be the constant in \eqref{eq:3.38} and choose $\kappa=\delta/\mathrm{C}.$ Since $[w]_{(-1,0)\times B_1}\leq[w]_{(-1,0)\times B_2}$, inserting this bound into \eqref{eq:3.38} gives
\begin{equation}
\begin{aligned}
[w]_{(-2^{-2},0)\times B_{1/2}}^{1-\frac{\epsilon}{2},\,2-\epsilon}
\leq{}&
2\delta
[w]_{(-1,0)\times B_2}^{1-\frac{\epsilon}{2},\,2-\epsilon}
+
\mathrm{C}(\|f\|_{L^\infty((-1,0)\times B_1)}
+
\|w\|_{L^\infty((-1,0)\times\mathbb{R}^N)}).
\end{aligned}
\end{equation}
Finally, arguing as in the proof of Theorem \ref{thm:interiorSchauder} (that is, absorbing the seminorm on the right-hand side by a covering argument), we obtain a constant $\mathrm{C}=\mathrm{C}(N,s,\epsilon)$ such that
\[
\|w\|_{(-2^{-2},0)\times B_{1/2}}^{1-\frac{\epsilon}{2},\,2-\epsilon}
\leq
\mathrm{C}\left(
\|f\|_{L^\infty((-1,0)\times B_1)}
+
\|w\|_{L^\infty((-1,0)\times\mathbb{R}^N)}
\right),
\]
which is the desired estimate. That completes the proof.
\end{proof}

\begin{remark}
In view of Remark \ref{rem:stable} and the subsequent discussion, particularly \eqref{eq:stable}, Theorem \ref{thm:Interiorbdddata} remains valid when the operator \(L=\Delta-(-\Delta)^s\) is replaced by the more general operator \(L=\Delta-\mathfrak{L}\), where \(\mathfrak{L}\) is defined in \eqref{eq:stableop}.
\end{remark}

\begin{corollary}\label{Cor1}
Let \(s\in(1/2,1)\), and suppose that \(u\) is a bounded weak solution of
\begin{equation*}
    \begin{aligned}
        \partial_t u-Lu=f
\quad\text{in}\quad (-1,0)\times\mathbb{R}^N, \text{ where } L=\Delta-(-\Delta)^s.
    \end{aligned}
\end{equation*}
Let \(0<\alpha<2s-1\), and define $\mathfrak{C}_0
:=
\|u\|_{L^\infty((-1,0)\times\mathbb{R}^N)}
+
\|f\|_{C^{\alpha/2,\alpha}_{t,x}((-1,0)\times\mathbb{R}^N)}.$
Then
\[
\|u\|_{C^{1+\alpha/2}_{t}((-1/2,0)\times\mathbb{R}^N)}
+
\|u\|_{C^{2+\alpha}_{x}((-1/2,0)\times\mathbb{R}^N)}
\leq C \mathfrak{C}_0,
\]
where \(C\) depends only on \(N\), \(s\), and \(\alpha\).
\end{corollary}

\begin{proof}
We apply Theorem \ref{thm:interiorSchauder} on a covering of
\(\mathbb{R}^N\) by balls. This gives
\[
\begin{aligned}
&\|u\|_{C^{1+\alpha/2}_{t}((-1/2,0)\times\mathbb{R}^N)}
+
\|u\|_{C^{2+\alpha}_{x}((-1/2,0)\times\mathbb{R}^N)}
\\
&\quad\leq
\mathrm{C}\Big(
\|u\|_{C^{\alpha/2,\alpha}_{t,x}((-3/4,0)\times\mathbb{R}^N)}
+
\|f\|_{C^{\alpha/2,\alpha}_{t,x}((-3/4,0)\times\mathbb{R}^N)}
\Big).
\end{aligned}
\]
Next, applying Theorem \ref{thm:Interiorbdddata} with
\(\varepsilon=2-\alpha\), again on a covering of \(\mathbb{R}^N\), yields
\[
\|u\|_{C^{\alpha/2,\alpha}_{t,x}((-3/4,0)\times\mathbb{R}^N)}
\leq
\mathrm{C}\left(
\|u\|_{L^\infty((-1,0)\times\mathbb{R}^N)}
+
\|f\|_{L^\infty((-1,0)\times\mathbb{R}^N)}
\right).
\]
Since
\[
\|f\|_{L^\infty((-1,0)\times\mathbb{R}^N)}
\leq
\|f\|_{C^{\alpha/2,\alpha}_{t,x}((-1,0)\times\mathbb{R}^N)},
\]
the desired estimate follows by combining the preceding inequalities.
\end{proof}
\section{Regularity up to the boundary}\label{Sec5}
	
	Let us start by proving a weak maximum principle to the parabolic mixed local-nonlocal operators, which will be useful to us in the sequel.

\begin{theorem}\label{weakmaxprin}
	Let $\Omega$ be a $C^{1,1}$ bounded domain of $\mathbb{R}^N$. Assume that $u \in W_2^{1,2}(Q_T)\cap L^2(0,T;H^s(\mathbb{R}^N)),$ satisfies
		$$\partial_t u -\Delta u +(-\Delta)^s u \ge 0 \quad \mbox{weakly in}\quad  Q_T.$$
	If $u \ge 0$ in $(0,T)\times (\mathbb{R}^N\setminus\Omega)$ and $u(0,\cdot) \ge 0$ a.e. in $\Omega$, then $u \ge 0$ a.e. in $Q_T$.
\end{theorem}
\begin{proof}
	Define the positive and negative parts of $u$ as
		$$u_+ \coloneqq \max\{u,0\} \quad \mbox{and} \quad u_- \coloneqq \max\{-u,0\},$$
	so that $u = u_+ - u_-$. Furthermore, since $u \ge 0$ in $(0,T)\times(\mathbb{R}^N\setminus\Omega)$, then $u_- \in \mathcal{X}(Q_T)$. Thus, $u_-$ is an admissible test function in the weak formulation, i.e.,
		\begin{equation}\label{weakformu}
			0 \le \int_0^T \int_\Omega \partial_t u\, u_-\, dx\,dt + \int_0^T \int_\Omega\nabla u \cdot \nabla u_-\, dx\,dt + \int_0^T\int_{\mathbb{R}^N} u(-\Delta)^su_-\, dx\, dt.
		\end{equation}
	
	Let us estimate each integral separately. First, by direct computations, we may state that	
    \begin{equation}\label{partialderivative}
			\int_0^T\int_\Omega \partial_tu\,u_-\, dx\, dt = -\frac12 \|u_{-}(T,\cdot)\|^2_{L^2(\Omega))},
		\end{equation}
	where we have used that $u(0,\cdot) \ge 0$ a.e. in $\Omega$. 
	
	Now, let us estimate the nonlocal part. First, note that standard computation yields
		\begin{equation}\label{nonlocal}
			\int_{\mathbb{R}^N} u(t,x) (-\Delta)^su_-(t,x)\ dx \le \dfrac{\mathrm{c}_{N,s}}{2} \int_{\mathbb{R}^N}\int_{\mathbb{R}^{N}} \dfrac{\big(u_+(t,x)-u_+(t,y)\big) \cdot \big(u_-(t,x)-u_-(t,y)\big)}{|x-y|^{N+2s}} \, dx\, dy.
		\end{equation}
	
	Finally, recalling that $\nabla u\cdot\nabla u^-=-|\nabla u^-|^2$ a.e. in $\Omega$, and employing \eqref{partialderivative} and \eqref{nonlocal} in \eqref{weakformu}, we conclude that
		\begin{eqnarray*}
			\int_0^T \int_\Omega |\nabla u_-|^2dx\, dt &\le& \dfrac{\mathrm{c}_{N,s}}{2} \int_0^T \int_{\mathbb{R}^N}\int_{\mathbb{R}^{N}} \dfrac{\big(u_+(t,x)-u_+(t,y)\big) \cdot \big(u_-(t,x)-u_-(t,y)\big)}{|x-y|^{N+2s}} \, dx\, dy\, dt \\
			&& -\dfrac{1}{2}\|u_-(T,\cdot)\|_{L^2(\Omega)}^2\\
			&\le& 0
		\end{eqnarray*}
	where we have used, in the last inequality, the fact that 
		$$\big(u_+(t,x)-u_+(t,y)\big) \cdot \big(u_-(t,x)-u_-(t,y)\big) \le 0,$$
	since $u_+$ and $u_-$ have disjoint supports. 
	
	Therefore, $\nabla u_- =0$ a.e. in $Q_T$. Thus, for a.e. $t \in (0,T)$, $u_-(t,\cdot)$ is a constant function on every component of $\Omega$. Finally, the exterior condition $u \ge 0$ in $(0,T) \times (\mathbb{R}^N\setminus\Omega)$ implies, in particular, that the trace of $u_-$ is zero on $\partial\Omega$ for almost every $t \in (0,T)$. Hence, the constant value of $u_-$ on each component of $\Omega$ must be zero. Consequently, $u_-(t,x) = 0$ a.e. in $Q_T$ which is equivalent to $u \ge 0$ a.e. in $Q_T$. This completes the proof.
\end{proof}
Next we proof a priori $L^p$ bound of the solution.
\begin{lemma} 
Let $\Omega\subset\mathbb{R}^N$ be a bounded domain $s\in(0,1)$, and $p>2$. For any weak solution $u \in W_2^{1,2}(Q_T)$ of
    \begin{equation}\label{eq:mixed-parabolic} \begin{cases}
    \partial_t u-\Delta u+(-\Delta)^s u=f(t,x) & \text{in } Q_T,\\ u=0 & \text{in } [0,T)\times(\mathbb{R}^N\setminus\Omega),\\ u(0,x)=0 & \text{in } \Omega, 
    \end{cases} 
    \end{equation}
with $f\in L^p(Q_T)$, one has $u\in L^p(Q_T)$ and 
    \begin{equation}\label{eq:Lp-estimate-mixed} 
    \|u\|_{L^p(Q_T)} \leq \mathrm{C}( T, \|f\|_{L^p(Q_T)}). 
    \end{equation}  
\end{lemma} 

\begin{proof}
	Extend $u(\cdot,t)$ by zero outside $\Omega$. Since	$u(\cdot,t)\in H_0^1(\Omega)$ for a.e. $t$, its zero extension belongs to $H^s(\mathbb{R}^N)$. The weak formulation reads
	\begin{equation}\label{eq:weak-formulation-parabolic}
		\begin{aligned}
			&\int_\Omega \partial_t u\,v\,dx +\int_\Omega \nabla u\cdot\nabla v\,dx +\frac{\mathrm{c}_{N,s}}{2}
			\iint_{\mathbb{R}^N\times\mathbb{R}^N}
			\frac{(u(x,t)-u(y,t))(v(x,t)-v(y,t))}
			{|x-y|^{N+2s}}\,dx\,dy\\
			&\quad=\int_\Omega f v\,dx
		\end{aligned}
	\end{equation}
for every $v\in H_0^1(\Omega)$ and a.e. $t\in(0,T)$. For $k>0$, define
	\[
	\mathrm{T}_k(z):=\max\{-k,\min\{z,k\}\},
	\quad
	\varphi(z):=|\mathrm{T}_k(z)|^{p-2}\mathrm{T}_k(z), \quad \mbox{and} \quad 
	\Phi(z):=\int_0^z\varphi(\tau)\,d\tau.
	\]
	Then $\Phi(0)=0$ and, by the chain rule for Lipschitz functions, $\partial_t\Phi(u)=\varphi(u)\partial_t u$ a.e. in $Q_T$. Since $\varphi$ is Lipschitz, $\varphi(0)=0$, and $|\varphi(u)|\leq k^{p-1}$, one has
	$\varphi(u)\in L^2(0,T;H_0^1(\Omega))$; hence $v=\varphi(u)$ is an	admissible test function.
	
	Taking $v=\varphi(u)$ in \eqref{eq:weak-formulation-parabolic}, the	nonlocal term is nonnegative because $\varphi$ is nondecreasing.	Consequently,
	\begin{equation}\label{eq:truncation-energy-parabolic}
		\frac{d}{dt}\int_\Omega\Phi(u)\,dx
		+\int_\Omega\varphi'(u)|\nabla u|^2\,dx
		\leq
		\int_\Omega f\varphi(u)\,dx.
	\end{equation}
	Define
	\[
	G(z):=\int_0^z\sqrt{\varphi'(\tau)}\,d\tau.
	\]
	Then $G(u)\in H_0^1(\Omega)$ and $|\nabla G(u)|^2=\varphi'(u)|\nabla u|^2$ a.e. in $\Omega$. Moreover,
	\[
	G(z)=\frac{2\sqrt{p-1}}{p}\,\operatorname{sgn}(z)|\mathrm{T}_k(z)|^{p/2},
	\]
	so the Poincar\'e inequality yields
	\begin{equation}\label{eq:truncation-poincare}
			\int_\Omega\varphi'(u)|\nabla u|^2\,dx\geq\lambda_1(\Omega)\int_\Omega|G(u)|^2\,dx=\frac{4(p-1)\lambda_1(\Omega)}{p^2}
			\|\mathrm{T}_k(u)\|_{L^p(\Omega)}^p.
	\end{equation}
	Combining \eqref{eq:truncation-energy-parabolic} and
	\eqref{eq:truncation-poincare}, we obtain
	$$\frac{d}{dt}\int_\Omega\Phi(u)\,dx+\frac{4(p-1)\lambda_1(\Omega)}{p^2}
		\|\mathrm{T}_k(u(t))\|_{L^p(\Omega)}^p\leq
		\int_\Omega |f|\,|\mathrm{T}_k(u)|^{p-1}\,dx.$$
	Integrating in time from $0$ to $t$ and using $u(0,x)=0$, we find
	$$\int_\Omega\Phi(u(t))\,dx+\frac{4(p-1)\lambda_1(\Omega)}{p^2}
		\int_0^t\|\mathrm{T}_k(u(\tau))\|_{L^p(\Omega)}^p\,d\tau\leq
		\int_0^t\int_\Omega |f|\,|\mathrm{T}_k(u)|^{p-1}\,dx\,d\tau.$$
	Dropping the nonnegative first term on the left and using
	$\Phi(z)=\frac1p|\mathrm{T}_k(z)|^p$, we get
	\[
	\frac1p\|\mathrm{T}_k(u(t))\|_{L^p(\Omega)}^p
	\leq
	\int_0^t\int_\Omega |f|\,|\mathrm{T}_k(u)|^{p-1}\,dx\,d\tau.
	\]
	By H\"older's and Young's inequality, we obtain
	\[
	\int_\Omega |f|\,|\mathrm{T}_k(u)|^{p-1}\,dx
	\leq
	\|f\|_{L^p(\Omega)}
	\|\mathrm{T}_k(u)\|_{L^p(\Omega)}^{p-1}\leq
	\frac1p\|f\|_{L^p(\Omega)}^p
	+\frac{p-1}{p}\|\mathrm{T}_k(u)\|_{L^p(\Omega)}^p.
	\]
	Hence
	\[
	\|\mathrm{T}_k(u(t))\|_{L^p(\Omega)}^p
	\leq
	\int_0^t\|f(\tau)\|_{L^p(\Omega)}^p\,d\tau
	+(p-1)\int_0^t\|\mathrm{T}_k(u(\tau))\|_{L^p(\Omega)}^p\,d\tau.
	\]
	Set $y_k(t):=\|\mathrm{T}_k(u(t))\|_{L^p(\Omega)}^p$ and $g(t):=\int_0^t\|f(\tau)\|_{L^p(\Omega)}^p\,d\tau$.	Then
	\[
	y_k(t)\leq g(t)+(p-1)\int_0^t y_k(\tau)\,d\tau.
	\]
	By Gronwall's inequality (see, e.g., \cite[Appendix B]{Evan22}),
	\[
	y_k(t)\leq g(t)e^{(p-1)t}
	\leq e^{(p-1)T}\|f\|_{L^p(Q_T)}^p.
	\]
	The bound is independent of $k$. Letting $k\to\infty$ and using the
	monotone convergence theorem, we obtain
	\[
	\|u(t)\|_{L^p(\Omega)}^p
	\leq e^{(p-1)T}\|f\|_{L^p(Q_T)}^p
	\]
	for a.e. $t\in(0,T)$. Integrating in $t$,
	\[
	\|u\|_{L^p(Q_T)}^p
	\leq T e^{(p-1)T}\|f\|_{L^p(Q_T)}^p,
	\]
	which is \eqref{eq:Lp-estimate-mixed}.
\end{proof}
The proof of the Theorem \ref{W2p-reg} is inspired by the ideas presented in \cite{SVWZ}. Thus, we will start by proving a $L^p(Q_T)$-estimate of the fractional operator $(-\Delta)^s$. 
\begin{lemma}\label{L<12Lp}
Let $\Omega$ be a $C^{1,1}$ domain in $\mathbb{R}^N$ and $s\in\left(0,\frac{N+1}{N+2}\right)$. Then, for any $p$ satisfying \eqref{rangep} and any $u\in W_p^{1,2}(Q_T)$ such that $u(t,\cdot) \in W_0^{1,p}(\Omega)$, for almost every $t\in [0,T]$, we have
\[
\|(-\Delta)^s u\|_{L^p(Q_T)}
\leq \mathrm{C}\Big(
\text{o}(\varepsilon)\|u\|_{W_p^{1,2}(Q_T)}
+\tau(\varepsilon)\|u\|_{L^p(Q_T)}
\Big),
\]
for every $\varepsilon>0$, where $C>0$ depends only on
$p$, $s$, $n$, and $\Omega$, while
$\text{o}(\varepsilon)\to0$ and $\tau(\varepsilon)$ is
unbounded as $\varepsilon\to0$.
\end{lemma}

\begin{proof}
We distinguish three cases. First, suppose that $s\in(0,\frac12)$. By \cite[Lemma 4.2]{SVWZ}, we have
    $$\|(-\Delta)^s u(t,\cdot)\|_{L^p(\Omega)}\le \mathrm{C}\Big(o(\varepsilon)\|u(t,\cdot)\|_{W^{2,p}(\Omega)}
    +\tau(\varepsilon)\|u(t,\cdot)\|_{L^p(\Omega)}\Big).$$
Since the constants in this estimate are independent of $t$, taking the $L^p(0,T)$ norm and applying Minkowski's inequality yields
    \begin{align*}
        \|(-\Delta)^s u\|_{L^p(Q_T)}
        &\le \mathrm{C}\Big(
        o(\varepsilon)\|u\|_{L^p(0,T;W^{2,p}(\Omega))}
        +\tau(\varepsilon)\|u\|_{L^p(Q_T)}
        \Big)\\
        &\le \mathrm{C}\Big(
        o(\varepsilon)\|u\|_{W_p^{1,2}(\Omega))}
        +\tau(\varepsilon)\|u\|_{L^p(Q_T)}
        \Big),
    \end{align*}
which gives the desired estimate.

Next, suppose that $s=\frac12$. In this case, \cite[Lemma 4.3]{SVWZ} gives
    $$\|(-\Delta)^s u(t,\cdot)\|_{L^p(\Omega)}\le \mathrm{C}\Big(o(\varepsilon)\|u(t,\cdot)\|_{W^{2,p}(\Omega)}
    +\tau(\varepsilon)\|u(t,\cdot)\|_{W^{1,p}(\Omega)}\Big).$$
To estimate the lower-order term, we use spatial interpolation: for every $\delta>0$,
    $$\|u(t,\cdot)\|_{W^{1,p}(\Omega)}\le\delta\|u(t,\cdot)\|_{W^{2,p}(\Omega)}+\mathrm{C}_\delta\|u(t,\cdot)\|_{L^p(\Omega)}.$$
Substituting this inequality into the preceding estimate, choosing $\delta$ in terms of $\varepsilon$, and relabeling
the coefficient functions, we obtain
    $$\|(-\Delta)^s u(t,\cdot)\|_{L^p(\Omega)}\le \mathrm{C}\Big(o(\varepsilon)\|u(t,\cdot)\|_{W^{2,p}(\Omega)}
    +\tau(\varepsilon)\|u(t,\cdot)\|_{L^p(\Omega)}\Big).$$
The desired estimate then follows by taking the time norm as in the first case.

Finally, consider $s\in(0,\frac{N+1}{N+2})$. Since $N<N+2<p<\frac{N}{2s-1}$, we may apply \cite[Lemma 4.4]{SVWZ}. Combining its estimate with the same spatial interpolation argument gives
    $$\|(-\Delta)^s u(t,\cdot)\|_{L^p(\Omega)}\le \mathrm{C}\Big(o(\varepsilon)\|u(t,\cdot)\|_{W^{2,p}(\Omega)}
    +\tau(\varepsilon)\|u(t,\cdot)\|_{L^p(\Omega)}\Big).$$
Taking the $L^p(0,T)$ norm once more completes the argument.
\end{proof}

Our next task is to establish, via the fixed point theorem, the existence and uniqueness of solutions to the linear perturbation
	$$\partial_t u -\Delta u + \lambda u = f(x,t) -(-\Delta)^su.$$
	We begin by recalling that if $p>1$ is given, there exists $\lambda_0\ge 1$ such that the problem
		$$\left\{
		\begin{array}{rcccl}
			\partial_t u - \Delta u + \lambda u & =& f & \text{in} & Q_T; \\
			u & = & 0 & \text{on} & [0,T)\times \partial \Omega; \\
			u(0,\cdot) &=& 0 & \text{in} & \Omega,
		\end{array}
		\right.$$
	admits a unique solution $u \in W_p^{1,2}(Q_T)$, such that $u(t,\cdot) \in W_0^{1,p}(\Omega)$ a.e. $t\in [0,T]$, for every $\lambda\ge \lambda_0$ whenever $f\in L^p(Q_T)$. Moreover, the following estimates hold:
	\begin{equation}\label{estnorm2p}
		\|u\|_{W_p^{1,2}(Q_T)} \le \mathrm{C}\|f\|_{L^p(Q_T)},
	\end{equation}
	and
	\begin{equation}\label{estnormp}
		(\lambda-\lambda_0)\|u\|_{L^p(Q_T)} \le \mathrm{C}\|f\|_{L^p(Q_T)},
	\end{equation}
	where the constant $\mathrm{C}>0$ depends only on the data of the problem, but is independent of $u$ and $\lambda$ (see, for instance, \cite[Chapter 5]{Krylov}).

	\begin{lemma}\label{existence}
		Let $\Omega\subset\mathbb{R}^N$ be a $C^{1,1}$-domain, and let $s \in \left(0,\frac{N+1}{N+2}\right)$, $f\in L^p(Q_T)$, with $p$ satisfying \eqref{rangep}. Then, there exists $\widetilde{\lambda}>0$ sufficiently large and independent of $f$, such that the problem
			$$\left\{\begin{array}{rcccl}
				\partial_t u -\Delta u + (-\Delta)^su + \lambda u & = & f,&  \text{in}& Q_T,\\
				u & =& 0, & \mbox{on}& [0,T)\times (\mathbb{R}^N\setminus \Omega);\\
				u(0,\cdot)&=&0,&  \mbox{in}& \Omega,
			\end{array}\right.$$
		admits a unique solution $u \in W_p^{1,2}(Q_T)$ for every $\lambda\ge \widetilde{\lambda}$.
	\end{lemma}
	\begin{proof}
		Fix any $p$ satisfying \eqref{rangep}. Consider the closed Banach subspace of $W_p^{1,2}(Q_T)$ defined by
			$$\mathcal{Z}_p \coloneqq \Big\{w \in W_p^{1,2}(Q_T) \;\; : \;\; w(t,\cdot) \in W_0^{1,p}(\Omega)\mbox{ a.e. and } \, w(0,\cdot)=0\Big\}.$$
		For any $w \in \mathcal{Z}_p$, Lemma \ref{L<12Lp} guarantees that $f - (-\Delta)^s w \in L^p(Q_T)$. Therefore, the problem
		\begin{equation}\label{solw}
			\left\{\begin{array}{rclcl}
				\partial_t u -\Delta u + \lambda u &=& f(x,t) - (-\Delta)^sw, & \mbox{in}& Q_T;\\
				u &=&0, & \mbox{on}& (0,T)\times \partial \Omega;\\
				u(0,\cdot) &=& 0,& \mbox{in}& \Omega,
			\end{array}\right.
		\end{equation}
		admits a unique solution $u \in \mathcal{Z}_p$. This allows us to define the operator
		$$
		\mathrm{T}_\lambda : \mathcal{Z}_p \longrightarrow \mathcal{Z}_p,
		$$
		by setting $\mathrm{T}_\lambda w = u$, where $u$ is the unique solution of \eqref{solw}. The strategy is then to show that $\mathrm{T}_\lambda$ is a contraction. Once this is established, the Banach fixed point theorem yields the existence and uniqueness of the desired solution.
		
		Indeed, let $w_1,w_2 \in \mathcal{Z}_p$ and $\mathrm{T}_\lambda w_1 =u_1$ and $\mathrm{T}_\lambda w_2 =u_2$. Then,
			$$\begin{cases}
				\partial_t \big(u_1-u_2\big)-\Delta\big(u_1-u_2\big) + \lambda(u_1-u_2) = -(-\Delta)^s\big(w_1-w_2\big),& \quad \mbox{in } Q_T;\\
				u_1-u_2 =0, & \mbox{on } [0,T)\times \partial \Omega;\\
				u_1(0,\cdot) - u_2(0,\cdot) = 0,& \mbox{in } \Omega.
			\end{cases}$$
		Let $\delta \in (0,1)$ be chosen later. By \eqref{estnorm2p} and Lemma \ref{L<12Lp}, we obtain
		\begin{eqnarray}\label{u1u2A}
			&&\|u_1-u_2\|_{W_p^{1,2}(Q_T)} \le \mathrm{C} \|(-\Delta)^s(w_1-w_2)\|_{L^p(Q_T)} \nonumber\\
			&& \le \mathrm{C}\left(\big(\text{o}(\varepsilon) + \tau(\varepsilon)\delta\big)\|w_1-w_2\|_{W_p^{1,2}(Q_T)} + \dfrac{\tau(\varepsilon)}{\delta}\|w_1-w_2\|_{L^p(Q_T)}\right).
		\end{eqnarray}
		By the same reasoning, but using \eqref{estnormp} instead of \eqref{estnorm2p}, we deduce
		\begin{equation}\label{u1u2B}
			(\lambda-\lambda_0)\|u_1-u_2\|_{L^p(Q_T)} \le \mathrm{C}\left(\big(\text{o}(\varepsilon) + \tau(\varepsilon)\delta\big)\|w_1-w_2\|_{W_p^{1,2}(Q_T)} + \dfrac{\tau(\varepsilon)}{\delta}\|w_1-w_2\|_{L^p(Q_T)}\right).
		\end{equation}
		Since the constant $\mathrm{C}$ is independent of $\lambda$, we may introduce the norm (equivalent to the standard one) in $W_p^{1,2}(Q_T)$ defined by
		$$\|\cdot\|_{\widetilde{2,p}}\coloneqq \|\cdot\|_{W_p^{1,2}(Q_T)} + (\lambda-\lambda_0)\|\cdot\|_{L^p(Q_T)}.$$
		Let $\gamma \in (0,1)$ be fixed. We first choose $\varepsilon,\delta > 0$ sufficiently small so that $\mathrm{C}\big(\text{o}(\varepsilon) + \tau(\varepsilon)\delta\big) \le \gamma.$
		Then we take $\widetilde{\lambda} > 0$ large enough such that $\mathrm{C}\frac{\tau(\varepsilon)}{\delta} \le (\widetilde{\lambda} -\lambda_0)\gamma.$ It follows from \eqref{u1u2A} and \eqref{u1u2B} that for all $\lambda \geq \widetilde{\lambda}$,
		\begin{eqnarray*}
			\|\mathrm{T}_\lambda w_1 - \mathrm{T}_\lambda w_2\|_{\widetilde{2,p}} &\le& \mathrm{C}\left(\big(\text{o}(\varepsilon) + \tau(\varepsilon)\delta\big)\|w_1-w_2\|_{W_p^{1,2}(Q_T)} + \dfrac{\tau(\varepsilon)}{\delta}\|w_1-w_2\|_{L^p(Q_T)}\right)\\
			&\le& \gamma \|w_1-w_2\|_{\widetilde{2,p}}.
		\end{eqnarray*}
		Therefore, $\mathrm{T}_\lambda$ is a contraction, and the result follows by the Banach fixed point theorem and extending the fixed point by zero outside $\Omega$.
	\end{proof}

The last step towards to prove Theorem \ref{W2p-reg} is the following result concerning the maximum principle, where we prove a $L^\infty(Q_T)$-estimates to solutions of the linear perturbation. 
	
	\begin{lemma}\label{linftyestimate}
		Let $\Omega \subset \mathbb{R}^N$ be a $C^{1,1}$-domain and $s \in \left(0,\frac{N+1}{N+2}\right)$. Assume that $g \in L^\infty(Q_T)$ and $\lambda \ge \widetilde{\lambda}$, where $\widetilde{\lambda}$ is given in Lemma \ref{existence}. Then, the problem
			$$\left\{\begin{array}{rcccl}
				\partial_t u -\Delta u + (-\Delta)^su + \lambda u &=& g,&  \mbox{in} & Q_T,\\
				u &=&0, & \mbox{on} & [0,T)\times (\mathbb{R}^N\setminus \Omega);\\
				u(0,\cdot)&=&0,&  \mbox{in}& \Omega,
			\end{array}\right.$$
		has a unique solution $u\in W_p^{1,2}(Q_T)$, with $p$ satisfying \eqref{rangep}, and
		$$
        \|u\|_\infty \le \mathrm{C}_\lambda \|g\|_\infty, \quad \mbox{where}\quad  \mathrm{C}_\lambda <\dfrac{1}{\lambda}.$$
	\end{lemma}
	
	We observe that, since $\Omega$ is a bounded domain, existence and uniqueness in the previous lemma follow directly from Lemma \ref{existence}. Hence, it remains to establish the $L^\infty$-norm estimate. The proof of this estimate will be based on the following two lemmas.
	
	\begin{lemma}\label{vcinfty}
		Assume that $s \in (0,1)$. Then, there exists $w\in C^\infty(\overline{\Omega})\cap W^{1,\infty}(\mathbb{R}^N)$ such that
		$$\left\{
		\begin{array}{rccl}
			- \Delta w + (-\Delta)^sw&\ge& 1, & \mbox{in} \ \Omega; \\
			w&>& 0, & \mbox{in}\ \overline{\Omega};\\
			w&\ge& 0, & \mbox{in} \ \mathbb{R}^N. 	
		\end{array}
		\right.$$
	\end{lemma}
	\begin{proof}
		See \cite[Lemma 4.8]{SVWZ}.
	\end{proof}
	
	\begin{lemma}\label{=1linftyestimate}
		Assume that $s \in \left(0,\frac{N+1}{N+2}\right)$. Then, the problem
			$$\left\{\begin{array}{rcccl}
				\partial_t u - \Delta u + (-\Delta)^s u +\lambda u &=&1,& \mbox{in}& Q_T;\\
				u&=&0,& \mbox{on}& [0,T)\times (\mathbb{R}^N\setminus \Omega);\\
				u(0,\cdot) &=& 0, & \mbox{in}& \Omega,
			\end{array}\right.$$
		has a unique solution $v_\lambda \in W_p^{1,2}(Q_T)\cap L^\infty(Q_T)$, with $p$ satisfying \eqref{rangep}. Furthermore, $v_\lambda$ satisfies
			$$\|v_\lambda\|_{L^\infty(Q_T)} \le \frac{1}{\lambda}.$$
	\end{lemma}
	\begin{proof}
		The existence and uniqueness of the solution $v_\lambda$ is guaranteed by Lemma \ref{existence}. Also, by Lemma \ref{vcinfty}, it follows that there exists $w \in C^\infty(\overline{\Omega})\cap W^{1,\infty}(\mathbb{R}^N)$ solution of
			$$\left\{
			\begin{array}{rccl}
				- \Delta w+(-\Delta)^s w&\ge& 1, & \mbox{in} \ \Omega; \\
				w&>& 0, & \mbox{in}\ \overline{\Omega};\\
				w&\ge& 0, & \mbox{in} \ \mathbb{R}^N. 	
			\end{array}
			\right.$$
		Next, set $\varphi(t)=\frac{1}{\lambda}\big(1-e^{-\lambda t}\big)$, and observe that $\varphi$ is a concave function with maximum value $\sup_{t\ge0}\varphi(t)=\frac{1}{\lambda}$. Further, by direct computations, we have
			$$-\Delta \varphi(w(x))= e^{-\lambda w(x)}\left(-\Delta w + \lambda \sum_{i=1}^N \left(\dfrac{\partial w}{\partial x_i}\right)^2\right) \quad \mbox{and} \quad  (-\Delta)^s \varphi(w(x)) \ge e^{-\lambda w(x)}(-\Delta)^s w(x)$$
		As a consequence, since $- \Delta w +(-\Delta)^s w \ge 1$, it follows that
		\begin{eqnarray}\label{ldlam}
			&&\partial_t \varphi(w(x)) - \Delta \varphi(w(x)) + (-\Delta)^s\varphi (w(x)) + \lambda \varphi(w(x)) \nonumber\\
			&& \ge e^{-\lambda w(x)} \left(- \Delta w +(-\Delta)^s w - 1 + \lambda \sum_{i=1}^N \left(\dfrac{\partial w}{\partial x_i}\right)^2 \right) +1 \ge 1.
		\end{eqnarray}
		On the other hand, recall that $v_\lambda$ satisfies $\partial_t v_\lambda- \Delta v_\lambda + (-\Delta)^sv_\lambda +\lambda v_\lambda =1$. Hence, comparing this with \eqref{ldlam}, we obtain that
		$$
        \partial_t \big(\varphi(w) - v_\lambda\big) - \Delta \big(\varphi(w) - v_\lambda\big) + (-\Delta)^s \big(\varphi(w) - v_\lambda\big) + \lambda \big(\varphi(w) - v_\lambda\big) \ge 0, \quad \mbox{in}\ Q_T.
        $$
		Furthermore, since $\varphi(w),v_\lambda\in C^0(\overline{Q_T})\cap W_p^{1,2}(Q_T)$ we may consider $p>N+2$ to ensure that $\varphi(w),v_\lambda \in W_2^{1,2}(Q_T)\cap L^2(0,T;H^s(\mathbb{R}^N))$. Thus, by the weak maximum principle Theorem \ref{weakmaxprin}, we get $v_\lambda(t,x) \le \varphi(w(x))$, a.e. in $Q_T$. Finally, since $\displaystyle \sup_{x\in\Omega} \varphi(w(x)) = \frac{1}{\lambda}$, we conclude that $\|v_\lambda\|_{L^\infty(Q_T)} \le \frac{1}{\lambda}$, which is the desired estimate.
	\end{proof}

Now, we are ready to prove Lemma \ref{linftyestimate}, as follows.
	
	\begin{proof}[\bf Proof of Lemma \ref{linftyestimate}]
		Observe that
		$$\partial_t \left(\dfrac{u}{\|g\|_\infty}\right) - \Delta \left(\dfrac{u}{\|g\|_\infty}\right) + (-\Delta)^s\left(\dfrac{u}{\|g\|_\infty}\right) + \lambda \left(\dfrac{u}{\|g\|_\infty}\right) \le 1, \quad \mbox{in} \quad  \Omega.$$
		On the other hand, combining this inequality with Lemma \ref{=1linftyestimate}, we obtain 
		$$\partial_t \left(v_\lambda - \dfrac{u}{\|g\|_\infty}\right) - \Delta \left(v_\lambda - \dfrac{u}{\|g\|_\infty}\right) + (-\Delta)^s\left(v_\lambda - \dfrac{u}{\|g\|_\infty}\right) + \lambda \left(v_\lambda - \dfrac{u}{\|g\|_\infty}\right) \ge 0, \quad \mbox{in} \quad \Omega.$$
		Observe that $v_\lambda - u \|g\|_\infty^{-1}$ belongs to $W_2^{1,2}(Q_T)\cap L^2(0,T;H^s(\mathbb{R}^N))$. Indeed, since $p$ satisfies \eqref{rangep}, one may ensures that $u \in W_p^{1,2}(Q_T) \subset W_2^{1,2}(Q_T)$. Moreover, for a.e. \(t\), \(u(t,\cdot)\in W^{2,p}(\Omega)\subset H^s(\Omega)\) and, since \(u(t,\cdot)\) vanishes on \(\partial\Omega\) and outside \(\Omega\), its zero extension belongs to \(H^s(\mathbb{R}^N)\); integrating in time gives \(u\in L^2(0,T;H^s(\mathbb{R}^N))\). The same holds for \(v_\lambda\), which was constructed with \(p>N+2\). Therefore, by applying the Theorem \ref{weakmaxprin} we get $u \le v_\lambda \|g\|_\infty$. Finally, the desired bound follows directly from the estimate of $\|v_\lambda\|_\infty$ provided in Lemma \ref{=1linftyestimate}.
	\end{proof}

Finally, we are able to prove the Theorem \ref{W2p-reg}, as follows.
	
	\begin{proof}[\bf Proof of Theorem \ref{W2p-reg}]
		Let us start by fixing $\lambda > \widetilde{\lambda}$, where $\widetilde{\lambda}$ is given in Lemma \ref{existence}. Let $u_0\in W_p^{1,2}(Q_T)$ be the unique solution, given by Lemma \ref{existence}, of
			$$\begin{cases}
				\partial_tu_0 -\Delta u_0 +(-\Delta)^su_0+ \lambda u_0 = f & \mbox{in } Q_T;\\
				u_0 = 0& \mbox{on } [0,T)\times (\mathbb{R}^N\setminus\Omega);\\
				u_0(0,\cdot)=0& \mbox{in } \Omega.
			\end{cases}$$
		Since $\lambda u_0$ belongs to $L^p(Q_T)$, we may consider, as before, $u_1$ as the unique solution of
			$$\begin{cases}
				\partial_tu_1 -\Delta u_1 +(-\Delta)^su_1+ \lambda u_1 = f + \lambda u_0 & \mbox{in } Q_T;\\
				u_1 = 0& \mbox{on } [0,T)\times (\mathbb{R}^N\setminus\Omega);\\
				u_1(0,\cdot)=0& \mbox{in } \Omega.
			\end{cases}$$
		Proceeding inductively, for any $k \in \mathbb{N}$ we set $u_k$ as the unique solution of
		\begin{equation}\label{eqtopasslimit}
			\begin{cases}
				\partial_tu_k -\Delta u_k +(-\Delta)^su_k+ \lambda u_k = f + \lambda u_{k-1} & \mbox{in } Q_T;\\
				u_k = 0& \mbox{on } [0,T)\times (\mathbb{R}^N\setminus\Omega);\\
				u_k(0,\cdot)=0& \mbox{in } \Omega.
			\end{cases}
		\end{equation}
	
		Notice also that, for any $k \in \mathbb{N}$, $u_{k+1}-u_k$ is solution of
			\begin{equation}\label{soluk}
				\partial_t\big(u_{k+1}-u_k\big) -\Delta (u_{k+1}-u_k\big) +(-\Delta)^s(u_{k+1}-u_k\big)+ \lambda (u_{k+1}-u_k\big) = \lambda (u_{k}-u_{k-1}\big) \quad \mbox{in } Q_T,
			\end{equation}	
		with $u_{k+1}-u_k = 0$ on $[0,T)\times(\mathbb{R}^N\setminus\Omega)$ and $(u_{k+1}-u_k)(0,\cdot) =0$ in $\Omega$. 
		
		Next, since $u_0 \in W_p^{1,2}(Q_T)$ the Sobolev embeddings yield that $u_0 \in L^{p_1}(Q_T)$ where
			$$\dfrac{1}{p_1} = \dfrac{1}{p} - \dfrac{2}{N+2}.$$
		Thus, $u_1-u_0$ satisfies
			$$\partial_t\big(u_{1}-u_0\big) -\Delta (u_{1}-u_0\big) +(-\Delta)^s(u_{1}-u_0\big)+ \lambda (u_{1}-u_0\big) = \lambda u_0 \in L^{p_1}(Q_T),$$
		with $u_1-u_0 = 0$ on $[0,T)\times(\mathbb{R}^N\setminus\Omega)$ and $(u_1-u_0)(0,\cdot) =0$ in $\Omega$. Thus the uniqueness of solution given by Lemma \ref{existence} yields that $u_1 - u_0 \in W_{p}^{1,2}(Q_T)\cap W_{p_1}^{1,2}(Q_T).$ Hence, by applying Sobolev embedding again, we ensure that $u_1-u_0 \in L^{p_2}(Q_T)$ with
			$$\dfrac{1}{p_2} = \dfrac{1}{p_1} - \dfrac{2}{N+2} = \dfrac{1}{p} - \dfrac{4}{N+2}.$$
		Thus, exactly as before one may prove that $u_2 - u_1 \in W_{p}^{1,2}(Q_T)\cap W_{p_2}^{1,2}(Q_T).$ Inductively, we may state that $u_{k} - u_{k-1} \in W_{p}^{1,2}(Q_T)\cap W_{p_k}^{1,2}(Q_T)$, where 
            $$
            \dfrac{1}{p_k} = \dfrac{1}{p} - \dfrac{2k}{N+2}, \quad \mbox{as long as}\quad k < \frac{N+2}{2p}.$$
				
		Next, setting $j \coloneqq \lfloor \frac{N+2}{2p}\rfloor$ where $\lfloor\cdot\rfloor$ stands for the floor function, we claim that
			\begin{equation}\label{claimuk}
				u_k - u_{k-1} \in L^\infty(Q_T), \quad \mbox{for any } k \ge j.
			\end{equation}
		
		Indeed, suppose first that $j=0$, i.e., $0< \frac{N+2}{2p}<1$. In this case, the Sobolev embedding yields $u_0 \in C^0(\overline{Q_T}) \subset L^\infty(Q_T)$. Next, suppose that $j < \frac{N+2}{2p} < j+1$, which implies that $p_j > \frac{N+2}{2}$. Thus, $u_k - u_{k-1} \in W_p^{1,2}(Q_T) \cap W_{p_k}^{1,2}(Q_T)$, with $p_k\ge p_j > \frac{N+2}{2},$ for any $k \ge j$, which implies, as before that, $u_k-u_{k-1} \in C^0(\overline{Q_T}) \subset L^\infty(Q_T)$. 
		
		Finally, suppose that $ j = \frac{N+2}{2p} \ge 1$. In this case, $p_{j-1} = \frac{N+2}{2}$, yielding
			$$u_{j-1} - u_{j-2} \in W_{\frac{N+2}{2}}^{1,2}(Q_T) \subset L^{N+2}(Q_T).$$
		Hence, we have
			$$\partial_t\big(u_j-u_{j-1}\big) -\Delta \big(u_j-u_{j-1}\big) +(-\Delta)^s\big(u_j-u_{j-1}\big)+ \lambda \big(u_j-u_{j-1}\big) = \lambda \big(u_{j-1}-u_{j-2}\big) \in L^{N+2}(Q_T).$$
		By applying again the uniqueness of solution given by Lemma \ref{existence}, we ensure that
			$$u_j - u_{j-1} \in W_p^{1,2}(Q_T)\cap W_{N+2}^{1,2}(Q_T).$$
		By interpolation, we know that $u_j - u_{j-1} \in W_q^{1,2}(Q_T)$, where $q \coloneqq \theta p + (1-\theta)(N+2)$, for any $\theta \in [0,1]$. Observe that by the very definition of $q$ and $j$, we get
			$$2-\dfrac{N+2}{q} = \dfrac{1-2\theta\left(1-\frac{1}{2j}\right)}{1-\theta\left(1-\frac{1}{2j}\right)} \eqcolon \alpha.$$
		Thus, we may choose $\theta>0$ small enough, such that $\alpha \in (0,1)$, i.e., $0 < 2 - \frac{N+2}{q} <1$, and then, employing Sobolev embedding, we have $u_j - u_{j-1} \in C_{t,x}^{\alpha/2,\alpha}(\overline{Q_T}) \subset L^\infty(Q_T)$. In any case, the claim \eqref{claimuk} follows. Moreover, since $u_{k+1} - u_k$ is solution of \eqref{soluk}, Lemma \ref{linftyestimate} yields
			$$
            \|u_{k+1} - u_k\|_{L^\infty(Q_T)} \le \mathrm{K} \|u_{k} - u_{k-1}\|_{L^\infty(Q_T)},
            $$
		for some $\mathrm{K} \in (0,1)$ independent of $k$. Thus, the $\{u_k\}_{k \ge j}$ is a Cauchy sequence in $L^\infty(Q_T)$, and then bounded.
		
		By Lemma \ref{L<12Lp} we know that $(-\Delta)^su_{k+1} \in L^p(\Omega)$ for any $s \in (0,1)$. Thus, combining the estimate in Lemma \ref{L<12Lp} with \eqref{estnorm2p} and \eqref{estnormp}, we obtain
		\begin{eqnarray*}
			\|u_{k+1}\|_{W_p^{1,2}(Q_T)} + (\lambda -\lambda_0)\|u_{k+1}\|_{L^p(Q_T)} &\le& \mathrm{C}\Big(\|f\|_{L^p(Q_T)} + \lambda \|u_k\|_{L^p(Q_T)} + \|(-\Delta)^su_{k+1}\|_{L^p(Q_T)}\Big) \\
			&\le& \mathrm{C}\Big(\text{o}(\varepsilon) \|u_{k+1}\|_{W_p^{1,2}(Q_T)} + \tau(\varepsilon)\|u_{k+1}\|_{L^p(Q_T)}\Big) \\
			&& + \mathrm{C}\|f\|_{L^p(Q_T)} + C\lambda \|u_k\|_{L^\infty(Q_T)},
		\end{eqnarray*}
		where the constant $\mathrm{C}>0$ is independent of both $\lambda$ and $u_k$. Now, fix any $\vartheta \in (0,1)$ independent of $k$. By choosing $\varepsilon>0$ sufficiently small, we may ensure that
			\begin{eqnarray*}
				\|u_{k+1}\|_{W_p^{1,2}(Q_T)} + (\lambda -\lambda_0)\|u_{k+1}\|_{L^p(Q_T)} &\le& \vartheta\Big( \|u_{k+1}\|_{W_p^{1,2}(Q_T)} + (\lambda-\lambda_0) \|u_{k+1}\|_{L^p(Q_T)}\Big) \\
				&&+ \mathrm{C}\|f\|_{L^p(Q_T)} + \mathrm{C}\lambda \|u_k\|_{L^\infty(Q_T)},
			\end{eqnarray*}
		and then, it follows that the sequence $\{u_k\}$ is bounded in $W_p^{1,2}(Q_T)$. Thus, there exists a subsequence (not relabeled) converging weakly to some $u \in W_p^{1,2}(Q_T)$, where we extend $u$ by zero outside $\Omega$.
		
		Moreover, Lemma \ref{L<12Lp} implies that $(-\Delta)^s$ is a linear bounded operator from $W_p^{1,2}(Q_T)$ into $L^p(Q_T)$. Therefore, for every $g \in L^{\frac{p}{p-1}}(Q_T)$,
		$$\int_0^T\int_\Omega g(-\Delta)^s u_k\ dx\ dt \to \int_0^T\int_\Omega g(-\Delta)^s u\ dx\ dt.$$
		In addition, standard weak convergence arguments ensure that
		  $$\int_0^T\int_\Omega g(-\Delta u_k)\ dx\ dt \to \int_0^T\int_\Omega g(-\Delta u)\ dx\ dt, \quad  \text{and}\quad \int_0^T\int_\Omega g\, \partial_t u_k\ dx\ dt \to \int_0^T\int_\Omega g\, \partial_t u\ dx\ dt,$$
		for all $g \in L^{\frac{p}{p-1}}(Q_T)$, as well. Passing to the limit of $k\to \infty$ in \eqref{eqtopasslimit}, the above results conclude that
		$$\left\{
		\begin{array}{rcccl}
			\partial_tu -\Delta u +(-\Delta)^su &=& f & \mbox{in} & Q_T;\\
			u &=& 0& \mbox{on}& [0,T)\times (\mathbb{R}^N\setminus\Omega);\\
			u(0,\cdot)&=&0& \mbox{in}& \Omega.
		\end{array}\right.$$
		Finally, applying the Calderon-Zygmund estimates to the parabolic problem (see, for instance, \cite[Chapter 5]{Krylov}) together with Lemma \ref{L<12Lp},  we deduce
		$$\|u\|_{W_p^{1,2}(Q_T)} \le \mathrm{C}\Big(\|u\|_{L^p(Q_T)} + \|f\|_{L^p(Q_T)}\Big),$$
		as desired, and the proof is complete.
	\end{proof}
Now we prove the gradient Holder regularity upto the boundary for the bounded data.
	\begin{proof}[\bf Proof of Theorem \ref{boundary_reg}]
		Since $f \in L^\infty(Q_T)$, Theorem \ref{W2p-reg} yields that the problem
		$$\partial_t u - \Delta u + (-\Delta)^su =f,$$
		has a unique solution $u \in W_p^{1,2}(Q_T)$ with $p$ satisfying \eqref{rangep}. Finally, by combining this with the Sobolev inequality, we obtain that $u \in C_{t,x}^{\frac{1+\alpha}{2},{1+\alpha}}(\overline{Q_T})$, with $\alpha>0$ satisfying
		$$\left\{
		\begin{array}{cl}
			\alpha \in (0,1), & \mbox{if} \ s\in \left(0,\frac{1}{2}\right]; \vspace{.15cm}\\
			\alpha \in \left(0,1-\dfrac{(N+2)(2s-1)}{N}\right), & \mbox{if}\ s\in \left(\frac{1}{2},\frac{N+1}{N+2}\right),
		\end{array}
		\right.$$
		and the result follows.
	\end{proof}

We end this section by proving higher regularity upto the boundary for continuous data.
\begin{proof}[\bf Proof of Theorem \ref{thm:parabolic-schauder}]
Since \(f\in C^{\alpha/2,\alpha}(\overline{Q_T})\) and \(Q_T\) is bounded, we have \(f\in L^p(Q_T)\) for every \(1<p<\infty\). By Theorem~\ref{W2p-reg}, for every \(p\in(1,\infty)\) the unique solution satisfies \(u\in W_p^{1,2}(Q_T)\) with
\begin{equation}\label{eq:para-higherint}
\|u\|_{W_p^{1,2}(Q_T)}
\leq \mathrm{C}\|f\|_{L^p(Q_T)}.
\end{equation}
Since \(s\in(0,1/2)\) and \(\alpha<1-2s\), we have \(2s+\alpha<1\) and \(2s+2\alpha-1<1-2s<1\). Choose \(p>N+2\) sufficiently large so that $\delta \coloneqq 1-\frac{N+2}{p} \in (0,1)$ satisfies $\delta > \max\{0,\,2s+2\alpha-1\}.$ By the parabolic Sobolev embedding \(W_p^{1,2}(Q_T)\hookrightarrow C^{\frac{1+\delta}{2},1+\delta}(\overline{Q_T})\), both \(u\) and \(\nabla_x u\) are continuous on \(\overline{Q_T}\) and satisfy, for all \(t,t'\in[0,T]\),
\begin{equation}\label{eq:para-holder-grad}
\|u(t,\cdot)-u(t',\cdot)\|_{L^\infty(\Omega)} \le C|t-t'|^{\frac{1+\delta}{2}},
\quad \text{and} \quad 
\|\nabla_x u(t,\cdot)-\nabla_x u(t',\cdot)\|_{L^\infty(\Omega)} \le \mathrm{C}|t-t'|^{\delta/2}.
\end{equation}
Identify \(u(t,\cdot)\) with its zero extension outside \(\Omega\) for each \(t\in[0,T]\). For fixed \(t,t'\in[0,T]\), set \(v\coloneqq u(t,\cdot)-u(t',\cdot)\). Since \(v\in C^1(\overline{\Omega})\) and \(v=0\) on \(\mathbb{R}^N\setminus\Omega\) (in particular on \(\partial\Omega\)), we have
\[
[v]_{C^{0,1}(\mathbb{R}^N)} \le \|\nabla_x v\|_{L^\infty(\Omega)} \le \mathrm{C}|t-t'|^{\delta/2},
\quad \text{and} \quad 
\|v\|_{L^\infty(\mathbb{R}^N)} \le \mathrm{C}|t-t'|^{\frac{1+\delta}{2}}.
\]
Next, because \(2s+\alpha < \min\{1,\,1+\delta-\alpha\}\), we may fix \(\beta\in(2s+\alpha,\,\min\{1,\,1+\delta-\alpha\})\). Interpolating between \(L^\infty(\mathbb{R}^N)\) and \(C^{0,1}(\mathbb{R}^N)\), for any \(x\neq y\in\mathbb{R}^N\) we have
\[
|v(x)-v(y)|
= |v(x)-v(y)|^{1-\beta}|v(x)-v(y)|^\beta
\le \bigl(2\|v\|_{L^\infty(\mathbb{R}^N)}\bigr)^{1-\beta}\bigl([v]_{C^{0,1}(\mathbb{R}^N)}|x-y|\bigr)^\beta,
\]
and hence
\[
[v]_{C^\beta(\mathbb{R}^N)}
\le 2^{1-\beta}\|v\|_{L^\infty(\mathbb{R}^N)}^{1-\beta}[v]_{C^{0,1}(\mathbb{R}^N)}^\beta
\le \mathrm{C}|t-t'|^{(1-\beta)\frac{1+\delta}{2}+\beta\frac{\delta}{2}}
= \mathrm{C}|t-t'|^{\frac{1+\delta-\beta}{2}}.
\]
Combining this with \(\|v\|_{L^\infty(\mathbb{R}^N)}\le \mathrm{C} T^{\beta/2}|t-t'|^{\frac{1+\delta-\beta}{2}}\) gives $\|v\|_{C^\beta(\mathbb{R}^N)} \le \mathrm{C}|t-t'|^{\frac{1+\delta-\beta}{2}}.$
Define \(g(t,x)\coloneqq (-\Delta)^s u(t,x)\). Since \(\beta\in(2s,1)\), the fractional Laplacian maps \(C^\beta(\mathbb{R}^N)\) boundedly into \(C^{\beta-2s}(\mathbb{R}^N)\), so
\[
\|g(t,\cdot)-g(t',\cdot)\|_{C^{\beta-2s}(\mathbb{R}^N)}
= \|(-\Delta)^s v\|_{C^{\beta-2s}(\mathbb{R}^N)}
\le \mathrm{C}\|v\|_{C^\beta(\mathbb{R}^N)}
\le \mathrm{C}|t-t'|^{\frac{1+\delta-\beta}{2}}.
\]
Because \(\beta-2s>\alpha\) and \(\frac{1+\delta-\beta}{2}>\frac{\alpha}{2}\), taking \(t'=0\) (noting \(g(0,\cdot)=0\)) yields
\begin{equation*}
\sup_{t\in[0,T]}\|g(t,\cdot)\|_{C^\alpha(\overline{\Omega})}<\infty
\end{equation*}
while  \(\|g(t,\cdot)-g(t',\cdot)\|_{L^\infty(\Omega)}\le \mathrm{C}|t-t'|^{\alpha/2}\). Thus \(g\in C^{\alpha/2,\alpha}(\overline{Q_T})\).
Now
\[
\partial_t u-\Delta u=f-g
\quad\text{in }Q_T, \quad \text{and} \quad f-g\in C^{\alpha/2,\alpha}(\overline{Q_T}).
\]
The compatibility condition at \(t=0\) holds because $f(0,x)=0$ and $g(0,x)=(-\Delta)^s u(0,x)=0$ as \(u(0,x)=0\). Therefore the classical parabolic Schauder estimate for the heat equation with zero lateral and initial data gives $u\in C^{1+\alpha/2,2+\alpha}(\overline{Q_T}).$
This completes the proof.
\end{proof}
\begin{remark}
The boundary regularity asserted in Theorem~\ref{thm:parabolic-schauder} is optimal in two respects. First, the restriction \(s\in(0,\frac12)\) is sharp from the viewpoint of boundary regularity. Indeed, \cite[Example 4.7]{CSZ26} shows that, for \(s\in(\frac12,1)\), solutions may fail to be \(C^2\) up to the boundary, even when the right-hand side is Hölder continuous up to the boundary. Second, in the range \(\alpha<1-2s\) and $s\in(0,1/2)$ , the spatial regularity \(C_x^{2+\alpha}\) obtained in Theorem~\ref{thm:parabolic-schauder} is, in general, optimal. More precisely, even for arbitrarily smooth data, one cannot generally expect solutions to possess spatial regularity beyond \(C_x^{2+\alpha}\) up to the boundary when \(f\in C_x^\alpha\). This limitation is demonstrated by the counterexample in \cite[Theorem 1.2]{AAC26}.
\end{remark}

\begin{remark}
    Let $v$ is a weak solution of 
    \begin{equation}\label{eq:Q}
	\left\{
	\begin{aligned}
		\partial_t v - L v &= \mathrm{F} && \text{in } Q_T \coloneqq (0,T)\times \Omega,\\
		v &= 0 && \text{in } [0,T)\times(\mathbb{R}^N\setminus\Omega),\\
		v(0,\cdot) &= v_0 && \text{in } \Omega, t=0.
	\end{aligned}
	\right.
	\tag{Q}
\end{equation}
for some $v_0\in C^{2,\alpha}(\overline{\Omega}).$
Then
\begin{enumerate}
    \item[(i)] If $\mathrm{F} \in L^\infty(Q_T)$ and $v \in L^\infty(Q_T)$, then $v \in C_{t,x}^{\frac{1+\alpha}{2},{1+\alpha}}(\overline{Q_T})$ for any $\alpha \in (0,\min\{1,2-2s\})$.
    \item[(ii)] If $\mathrm{F}(0,x)=0$ and $\mathrm{F}\in C^{\alpha/2,\alpha}(\overline{Q_T})$ for $\alpha<1-2s$, then \( v\in C^{1+\frac{\alpha}{2},2+\alpha}(\overline{Q_T}). \) 
\end{enumerate}
Indeed set
\[
u(t,x)
=
\begin{cases}
v(t,x)-v_0(x), & (t,x)\in[0,T) \times \Omega,\\
0, & (t,x)\in [0,T) \times (\mathbb{R}^n\setminus\Omega).
\end{cases}
\]
Then \(u\) solves \eqref{eq:P} for $f=\mathrm{F}+Lv_0.$ Since \(v_0\in C^{2,\alpha}(\overline{\Omega})\), the function \(Lv_0\) has the regularity required to apply Theorems \ref{boundary_reg} and \ref{thm:parabolic-schauder}. Applying these results to \(u\), and recalling that \(v=u+v_0\) in \(Q_T\), yields the stated conclusions.
\end{remark}

\section{Application to an Alt-Phillips mixed local/nonlocal model}

As an application of our approach, we derive improved growth estimates at interior branching points of a parabolic two-phase Alt--Phillips problem coupling local and nonlocal diffusion.

 We begin by recalling the following lemma inspired from \cite[Lemma 3.1]{DTU25}.
\begin{lemma}\label{lem:poly}
Let \( u \in C^{\frac{2+\alpha}{2},2+\alpha}(\mathbb{R}^{N+1}) \), where \( \alpha \in (0,1) \). Suppose that
\[
u(0) = 0, \quad |Du(0)| = 0, \quad |D^{2}u(0)| = 0, \quad u_t(0,0)=0
\]
and
\[
\sup_{0<r<\frac{1}{2}} r^{2+\alpha-\beta} ([\partial_t u]_{C^{\alpha/2,\alpha}(Q_r)}+[D^2 u]_{C^{\alpha/2,\alpha}(Q_r)}) \leq A,
\]
for some \( \beta > 2+ \alpha \) and a constant \( A > 0 \). Then
\[
|u(x)| \leq A |x|^{\beta}, \quad x \in Q_{\frac{1}{2}}.
\]
\end{lemma}

\begin{proof}[{\bf Proof of Theorem \ref{MThm}}]
Since $u\in L^{\infty}(\RR^{N+1})$, then $\sigma_\gamma(u)$ is also bounded. Thus, by Corollary \ref{Cor1}  we have 
\begin{equation*}
    \|u\|_{C^{1+\gamma/2,2+\gamma}(Q_{1/2})}\leq \mathrm{C}_0 ( \|u\|_{L^{\infty}(\RR^{N+1})}+\|u\|_{C^{\gamma/2,\gamma}(Q_1)})
\end{equation*}
when $\gamma<\frac{2s-1}{2s+1}<2s-1.$
Without loss of generality, we may assume $(t_0,y_0)=(0,0)$. We aim to prove that
\begin{equation}
\label{eq:goal}
|u(x)| \leq \mathrm{C} (|t|^{1/2}+ |x|)^{\frac{2}{1-\gamma}}.
\end{equation}
We argue by contradiction and assume that \eqref{eq:goal} fails. Then there exist sequences 
$u_k $ that solves \eqref{eqn:main1} and points $(t_k,x_k) \in Q_1$ such that
\begin{equation}\label{eq:ukcond}
    u_k(0,0) = |Du_k(0,0)| = |D^2 u_k(0,0)|= 0,  \quad \text{ and } \quad [u_k]_{C^{1+\gamma/2,2+\gamma}(Q_{1/2})} \leq 2\mathrm{C}.
\end{equation}
Moreover 
\begin{equation}
\label{eq:contradiction1}
|u_k(x_k)| > k\,(|t|^{1/2}+ |x|)^{\frac{2}{1-\gamma}}.
\end{equation}
Define
\[
\theta_k(r') := \sup_{r'<r<1/2} r^{2+\gamma - \frac{2}{1-\gamma}} 
[u_k]_{C^{1+\gamma/2, 2+\gamma}(Q_r)}.
\]
Observe that $2+\gamma < \frac{2}{1-\gamma} ,$
and hence
\[
\lim_{r' \to 0} \theta_k(r') 
= \sup_{0<r<1/2} r^{2+\gamma - \frac{2}{1-\gamma}} 
[u_k]_{C^{1+\gamma/2, 2+\gamma}(Q_r)}.
\]
From \eqref{eq:contradiction1} and Lemma \ref{lem:poly}, it follows that
\begin{equation}\label{eqn:thetageqk}
    \lim_{r' \to 0} \theta_k(r') > k.
\end{equation}
Thus, there exists a sequence $r_k > \frac{1}{k}$ such that
\begin{equation}
\label{eq:rk}
r_k^{2+\gamma - \frac{2}{1-\gamma}} 
[u_k]_{C^{1+\gamma/2, 2+\gamma}(Q_r)}
\geq \frac{1}{2}\theta_k(1/k)
\geq \frac{1}{2}\theta_k(r_k).
\end{equation}
From \eqref{eqn:thetageqk} and the first inequality in \eqref{eq:rk}, we deduce that
\[
r_k \to 0 \quad \text{as}\quad  k \to \infty.
\]
Define the rescaled functions
\[
v_k(t,x) := \frac{u_k(r_k^2t, r_k x)}{\theta_k(r_k)\, r_k^{\frac{2}{1-\gamma}}}.
\]
\noindent
For $1 \leq R \leq \frac{1}{2r_k}$, we have
\begin{align}
[v_k]_{C^{1+\gamma/2, 2+\gamma}(Q_R)}
&= \frac{1}{\theta_k(r_k)\, r_k^{\frac{2}{1-\gamma}}}
\, [u_k]_{C^{1+\gamma/2, 2+\gamma}(Q_{r_kR})} \, r_k^{ 2+\gamma} \\
&= \frac{(r_k R)^{2+\gamma - \frac{2}{1-\gamma}}}{\theta_k(r_k)}
[u_k]_{C^{1+\gamma/2, 2+\gamma}(Q_{r_kR})}
\, R^{\frac{2}{1-\gamma} - (2+\gamma)}.
\label{eq:vk_holder}
\end{align}
Since
\[
(r_k R)^{2+\gamma - \frac{2}{1-\gamma}}
[u_k]_{C^{1+\gamma/2, 2+\gamma}(Q_{r_kR})}
\leq \theta_k(r_k R) \leq \theta_k(r_k),
\]
from \eqref{eq:vk_holder} we obtain
\begin{equation}
\begin{aligned}
    [D^2 v_k]_{C^{\gamma/2,\gamma}(Q_R)} &\leq R^{\frac{2}{1-\gamma} - (2+\gamma)},
\quad \forall R \geq 1,
\\
[\partial_t v_k]_{C^{\gamma/2,\gamma}(Q_R)} &\leq R^{\frac{2}{1-\gamma} - (2+\gamma)},
\quad \forall R \geq 1,
\end{aligned}
\label{eq:vk_growth}
\end{equation}
Since \((0,0)\) is a branching point for \(v_k\), the mean value theorem and \eqref{eq:vk_growth} yield
\begin{equation}
    \begin{aligned}
        |v_k(t,x)| &\leq |\partial_t v_k (\tau,x)| |t| + |D v_k(0,\xi)|\,|x| 
        \\
        &\leq  |\partial_t v_k (\tau,x)| |t|+  |D^2 v_k(0,\xi')|\,|x|^2
        \\
        &
\leq ( [\partial_t v_k]_{C^{\gamma/2,\gamma}(Q_R)} + [D^2 v_k]_{C^{\gamma/2,\gamma}(Q_R)}\,)(|t|^{1/2}+|x|)^{2+\gamma}
\\
&\leq R^{\frac{2}{1-\gamma} - (2+\gamma)}(|t|^{1/2}+|x|)^{2+\gamma}, \forall R\geq 1
    \end{aligned}
\end{equation}
where $\tau$ lies on the segment the joining $0$ and $t,$ \( \xi \) lies on the segment joining \(0\) and \(x\), and \( \xi' \) lies on the segment joining \(0\) and \( \xi \). Let \( \eta \in C_c^\infty(Q_1) \) be such that \( \eta \equiv 1 \) in \( Q_{1/2} \). Then, for any unit vector \( e\in \RR^N \), we have
\begin{equation*}
    \begin{aligned}
        \iint_{Q_1} \eta\, D_{ee} v_k \, dx \;dt
&= \iint_{Q_1} D_{ee} \eta \, v_k \, dx \; dt \leq \mathrm{C}_N,
\\
\iint_{Q_1} \eta\, \partial_t v_k \, dx\,dt
&= -\iint_{Q_1} \partial_t \eta\, v_k \, dx\,dt \leq \mathrm{C}_N,
    \end{aligned}
\end{equation*}
for some constant \( \mathrm{C}_N > 0 \) depending only on \( N \).   Consequently, there exist points $z_1,z_2\in Q_1$ such that
\[
|D^2v_k(z_1)|\leq \mathrm{C}_N
\quad \text{and} \quad
|\partial_t v_k(z_2)|\leq \mathrm{C}_N.
\]
Using \eqref{eq:vk_growth} again, we obtain for $(t,x) \in Q_R$,
\begin{equation*}
    \begin{aligned}
        |D_{ee} v_k(t,x) - D_{ee} v_k(z_1)|
&\leq [D^2 v_k]_{C^{\frac{\gamma}{2},\gamma}(Q_R)}\, d_p\big((t,x), z_1\big)^{\gamma}
\\
&\leq R^{\frac{2}{1-\gamma} - (2+\gamma)}\, d_p\big((t,x), z_1\big)^{\gamma},
\\[1 mm]
|\partial_t v_k(t,x) - \partial_t v_k(z_2)|
&\leq [\partial_t v_k]_{C^{\frac{\gamma}{2},\gamma}(Q_R)}\, d_p\big((t,x), z_2\big)^{\gamma}
\\
&\leq R^{\frac{2}{1-\gamma} - (2+\gamma)}\, d_p\big((t,x), z_2\big)^{\gamma}.
    \end{aligned}
\end{equation*}
where 
\[
d_{p}(z_1,z_2)
:=|t_1-t_2|^{1/2}+|x_1-x_2|,
\quad z_i=(t_i,x_i).
\]
Hence, for $(t,x) \in Q_R$ and $1 \leq R \leq \frac{1}{2 r_k}$, we conclude that
\[
|D_{ee} v_k(t,x)| + |\partial_t v_k(t,x)|
\leq \mathrm{C}_N + \mathrm{C} R^{\frac{2}{1-\gamma} - (2+\gamma)} R^{\gamma}
\leq \mathrm{C} R^{\frac{2}{1-\gamma}-2},
\]
for some constant $\mathrm{C} > 0$ depending only on $N$.
 Now up to a subsequence, \( v_k \to v_0 \) in \( C^{1+\gamma/2,2+\gamma}_{\mathrm{loc}}(Q_R) \) as \( k \to \infty \). Moreover, by \eqref{eq:vk_growth},
\begin{equation}\label{eq:vogrowth}
    [v_0]_{C^{1+\gamma/2,2+\gamma}(Q_R)} \leq \mathrm{C} R^{\frac{2}{1-\gamma} - (2+\gamma)} \quad \text{for all } R \geq 1.
\end{equation}
Moreover,
\begin{equation}\label{eq:vobranching}
  v_0(0) = |Dv_0(0)| = |D^2v_0(0)|=0,
  \end{equation}
and from \eqref{eq:rk}, we deduce
\begin{equation}
[v_0]_{C^{1+\gamma/2,2+\gamma}(Q_1)} \geq \frac{1}{2}.
\label{eq:nontrivial}
\end{equation}
Now, for any $t\in (0,T)$ and \(h\in\mathbb{R}^N\), thanks to the mean value theorem and \eqref{eq:vk_growth}, for \(|x|\geq 1\), we have
\[
\begin{aligned}
|v_k(t,x+h)-v_k(t,x)|
&\leq |Dv_k(t,\eta)|\,|h|\\
&\leq |D^2v_k(t,\eta')|(|x|+|h|)|h|\\
&\leq [v_k]_{C^{\frac{2+\gamma}{2}, 2+\gamma}(Q_{(0,T)\times B_{|x|+|h|})}} 
(|x|+|h|)^{1+\gamma}|h|\\
&\leq \mathrm{C}_h (1+ |x|^{\frac{2}{1-\gamma}-1}),
\end{aligned}
\]
where \(\mathrm{C}_h>0\) is a constant depending only on \(h\) and \(\frac{2}{1-\gamma}\) and uniform in $t$. Here, \(\eta\) is a point on the line segment connecting \(x\) to \(x+h\), and \(\eta'\) is a point on the line segment connecting the origin to \(h\). Since \(\gamma\in(0,\frac{2s-1}{2s+1})\), we can guarantees that the right-hand side belongs to \(L^1_s(\mathbb{R}^N)\) and the constant is uniform in $(0,T)$. Furthermore, as $v_k$ solves 
\begin{equation}\label{eq:vk_pde_parabolic}
\begin{aligned}
\big(\partial_t -\Delta + r_k^{2-2s} \flap \big)&\big(v_k(t+\tau, x+h ) - v_k(t,x)\big) \\
&= -\frac{1}{\theta_k(r_k)\, r_k^{\frac{2\gamma}{1-\gamma}}}
\Big[
\big(u_k(r_k^2( t+\tau),r_k(x+h))\big)_+^\gamma - \big(u_k( r_k^2 t, r_k x)\big)_+^\gamma \\
&\quad\quad\quad\quad - \big(u_k(r_k^2( t+\tau), r_k(x+h)\big)_-^\gamma + \big(u_k(r_k^2 t, r_k x )\big)_-^\gamma
\Big].
\end{aligned}
\end{equation}
Passing to the limit as $k \to \infty$ in \eqref{eq:vk_pde_parabolic}, we arrive at
\[
\big(\partial_t -\Delta \big)\big(v_0(x+h, t+\tau) - v_0(x, t)\big) = 0 \quad \text{in}\quad  \mathbb{R}^N \times (-\infty, 0].
\]
Finally, since $(0,0)$ is a branching point for $u_k$, the rescaling implies that $(0,0)$ is also a branching point for $v_0$. By \eqref{eq:vogrowth}, we have $|v_0(x)| \leq \mathrm{C}\big(1 + |x|^{\lfloor \frac{2}{1-\gamma} \rfloor}\big).$
In view of \eqref{eq:vobranching}, an application of Liouville's theorem (see Lemma \ref{lem:Liouvelli} ) yields
\(
v_0 \equiv 0.
\)
This contradicts \eqref{eq:nontrivial}, namely
\[
[v_0]_{C^{2+\gamma}(B_1)} \geq \frac{1}{2}.
\]
Hence, the assumption was false, and the desired estimate holds.
\end{proof}
\appendix
\section{Existence Result}

In this Appendix, we establish the existence and uniqueness of weak solutions to an evolution equation coupling local and fractional diffusion with homogeneous exterior Dirichlet data. This result underpins the first part of the manuscript by ensuring that the solution class under consideration is nonempty. The proof uses Galerkin approximations based on Dirichlet Laplacian eigenfunctions. Continuity and coercivity of the associated bilinear form yield uniform energy bounds and time-derivative estimates, enabling passage to the limit by weak compactness. Uniqueness follows from an energy estimate for the difference of two solutions.

\begin{theorem}
Let $\Omega\subset\mathbb{R}^N$ be a bounded Lipschitz domain,
$T>0$, and $s\in(0,1)$. Assume that
\[
u_0\in L^2(\Omega),
\quad \text{and}\quad 
f\in L^2(0,T;H^{-1}(\Omega)).
\]
Then the initial-boundary value problem
\begin{equation}\label{eq:main-problem}
\begin{cases}
\partial_t u-\Delta u+(-\Delta)^s u=f(t,x)
&\text{in }(0,T)\times\Omega,\\
u=0&\text{in }(0,T)\times\Omega^c,\\
u(0,x)=u_0(x)&\text{in }\Omega,
\end{cases}
\end{equation}
admits a unique weak solution
\[
u\in L^2(0,T;H_0^1(\Omega)), \quad \text{such that}\quad \partial_t u\in L^2(0,T;H^{-1}(\Omega)).
\]
\end{theorem}

\begin{proof}
We equip $H_0^1(\Omega)$ with the norm $\|v\|_{H_0^1(\Omega)}:=\|\nabla v\|_{L^2(\Omega)}$ (equivalent to the full $H^1$-norm by Poincar\'e's inequality) and identify every $v\in H_0^1(\Omega)$ with its zero extension to $\mathbb{R}^N$. Since $\Omega$ is bounded and $s\in(0,1)$, the continuous embeddings $H_0^1(\Omega)\hookrightarrow H^1(\mathbb{R}^N)\hookrightarrow H^s(\mathbb{R}^N)$ yield a constant $\mathrm{C}_1=\mathrm{C}_1(\Omega,N,s)>0$ such that
\[
[v]_s^2
:=\iint_{\mathbb{R}^{2N}}\frac{|v(x)-v(y)|^2}{|x-y|^{N+2s}}\,dx\,dy
\leq \mathrm{C}_1\|v\|_{H_0^1(\Omega)}^2
\quad\forall v\in H_0^1(\Omega).
\]
Define $a:H_0^1(\Omega)\times H_0^1(\Omega)\to\mathbb{R}$ by
\begin{equation}\label{eq:bilinear-form}
a(u,v):=\int_{\Omega}\nabla u\cdot\nabla v\,dx
+\frac{\mathrm{C}_{N,s}}{2}\iint_{\mathbb{R}^{2N}}
\frac{(u(x)-u(y))(v(x)-v(y))}{|x-y|^{N+2s}}\,dx\,dy.
\end{equation}
By the Cauchy--Schwarz inequality and the embedding above, $a$ is symmetric, continuous, and coercive on $H_0^1(\Omega)$:
\begin{equation}\label{eq:a-properties}
|a(u,v)|\leq \mathrm{M}\|u\|_{H_0^1(\Omega)}\|v\|_{H_0^1(\Omega)},
\quad \text{and} \quad 
a(u,u)\geq \|u\|_{H_0^1(\Omega)}^2,
\end{equation}
where $\mathrm{M}:=1+\frac{\mathrm{C}_{N,s}}{2}\mathrm{C}_1$.
Let $\{w_j\}_{j=1}^\infty\subset H_0^1(\Omega)$ be the eigenfunctions of the Dirichlet Laplacian $-\Delta$ on $\Omega$, normalized to form an orthonormal basis of $L^2(\Omega)$ and an orthogonal basis of $H_0^1(\Omega)$. For each $n\in\mathbb{N}$, set $\mathbb{V}_n:=\operatorname{span}\{w_1,\dots,w_n\}$ and seek an approximate solution
\[
u_n(t,x)=\sum_{j=1}^n h_{jn}(t)\,w_j(x)
\]
satisfying, for a.e.\ $t\in(0,T)$ and all $i=1,\dots,n$,
\begin{equation}\label{eq:galerkin}
\begin{cases}
\displaystyle\int_{\Omega}\partial_t u_n(t)\,w_i\,dx
+a(u_n(t),w_i)
= \int_{\Omega} f(t,x)\;w_i \; dx\\[6pt]
h_{in}(0)=(u_0,w_i)_{L^2(\Omega)}.
\end{cases}
\end{equation}
Setting $h_n(t):=(h_{1n}(t),\dots,h_{nn}(t))^\top$, the system \eqref{eq:galerkin} reads
\[
h_n'(t)+\mathscr{A}_n h_n(t)=\mathrm{F}_n(t),
\quad \text{and} \quad 
h_n(0)=h_{n,0},
\]
where $(\mathscr{A}_n)_{ij}:=a(w_j,w_i)$ is a constant, symmetric, positive-definite $n\times n$ matrix and $(\mathrm{F}_n(t))_i:=\int_{\Omega }f(t,x)\;w_i\;dx\in L^2(0,T)$. By the variation-of-constants formula, this linear ODE system admits a unique solution $h_n\in H^1(0,T;\mathbb{R}^N)$.
\par
Multiplying \eqref{eq:galerkin} by $h_{in}(t)$ and summing over $i=1,\dots,n$, we obtain for a.e.\ $t\in(0,T)$:
\[
\frac{1}{2}\frac{d}{dt}\|u_n(t)\|_{L^2(\Omega)}^2
+a(u_n(t),u_n(t))
=\langle f(t),u_n(t)\rangle.
\]
Using \eqref{eq:a-properties} and Young's inequality gives
\[
\frac{1}{2}\frac{d}{dt}\|u_n(t)\|_{L^2(\Omega)}^2
+\|u_n(t)\|_{H_0^1(\Omega)}^2
\leq \frac{1}{2}\|f(t)\|_{H^{-1}(\Omega)}^2
+\frac{1}{2}\|u_n(t)\|_{H_0^1(\Omega)}^2.
\]
Rearranging and integrating over $(0,t)$ for any $t\in[0,T]$, and noting that $\|u_n(0)\|_{L^2(\Omega)}\leq \|u_0\|_{L^2(\Omega)}$, we deduce
\begin{equation}\label{eq:un-bound}
\|u_n(t)\|_{L^2(\Omega)}^2
+\int_0^t\|u_n(\tau)\|_{H_0^1(\Omega)}^2\,d\tau
\leq \|u_0\|_{L^2(\Omega)}^2
+\|f\|_{L^2(0,T;H^{-1}(\Omega))}^2.
\end{equation}
Hence $\{u_n\}$ is uniformly bounded in $L^\infty(0,T;L^2(\Omega))$ and $L^2(0,T;H_0^1(\Omega))$.
\par
Next, let $\mathscr{P}_n:L^2(\Omega)\to \mathbb{V}_n$ be the $L^2$-orthogonal projection. Since $\{w_j\}$ are the Dirichlet Laplacian eigenfunctions, $\mathscr{P}_n$ is also the $H_0^1$-orthogonal projection onto $\mathbb{V}_n$, so $\|\mathscr{P}_n v\|_{H_0^1(\Omega)}\leq\|v\|_{H_0^1(\Omega)}$ for all $v\in H_0^1(\Omega)$. By \eqref{eq:galerkin} and \eqref{eq:a-properties}, for any $v\in H_0^1(\Omega)$ and a.e.\ $t\in(0,T)$,
\begin{align*}
|\langle \partial_t u_n(t),v\rangle|
&=|(\partial_t u_n(t),\mathscr{P}_n v)_{L^2(\Omega)}|
=|\langle f(t),\mathscr{P}_n v\rangle - a(u_n(t),\mathscr{P}_n v)|\\
&\leq \big(\|f(t)\|_{H^{-1}(\Omega)}
+\mathrm{M}\|u_n(t)\|_{H_0^1(\Omega)}\big)\|v\|_{H_0^1(\Omega)}.
\end{align*}
Taking the supremum over $\|v\|_{H_0^1(\Omega)}\leq 1$, squaring, and integrating over $(0,T)$, we obtain via \eqref{eq:un-bound} that
\begin{align}\label{eq:dt-un-bound}
\|\partial_t u_n\|_{L^2(0,T;H^{-1}(\Omega))}^2
&\leq 2\|f\|_{L^2(0,T;H^{-1}(\Omega))}^2
+2\mathrm{M}^2\|u_n\|_{L^2(0,T;H_0^1(\Omega))}^2 \nonumber\\
&\leq \mathrm{C}_2\left(\|u_0\|_{L^2(\Omega)}^2
+\|f\|_{L^2(0,T;H^{-1}(\Omega))}^2\right),
\end{align}
where $\mathrm{C}_2=2(1+\mathrm{M}^2)$.
\par
By \eqref{eq:un-bound}--\eqref{eq:dt-un-bound}, there exist a subsequence (still denoted $\{u_n\}$) and functions $u\in L^2(0,T;H_0^1(\Omega))\cap L^\infty(0,T;L^2(\Omega))$ and $g\in L^2(0,T;H^{-1}(\Omega))$ such that
\begin{align*}
u_n &\rightharpoonup u &&\text{weakly in } L^2(0,T;H_0^1(\Omega)),\\
u_n &\overset{*}{\rightharpoonup} u &&\text{weakly-* in } L^\infty(0,T;L^2(\Omega)),\\
\partial_t u_n &\rightharpoonup g &&\text{weakly in } L^2(0,T;H^{-1}(\Omega)).
\end{align*}
To identify $g=\partial_t u$, let $\varphi\in C_c^\infty(0,T)$ and $v\in H_0^1(\Omega)$. Integrating by parts in time gives
\[
\int_0^T\langle\partial_t u_n(t),v\rangle\varphi(t)\,dt
=-\int_0^T(u_n(t),v)_{L^2(\Omega)}\varphi'(t)\,dt.
\]
Letting $n\to\infty$ yields
\[
\int_0^T\langle g(t),v\rangle\varphi(t)\,dt
=-\int_0^T(u(t),v)_{L^2(\Omega)}\varphi'(t)\,dt,
\]
so $g=\partial_t u$ in the distributional sense, and hence $\partial_t u\in L^2(0,T;H^{-1}(\Omega))$.
\par
Now fix $i\in\mathbb{N}$ and $\varphi\in C_c^\infty(0,T)$. For all $n\geq i$, multiplying \eqref{eq:galerkin} by $\varphi(t)$, integrating over $(0,T)$, and passing to the limit $n\to\infty$ gives
\[
\int_0^T\langle\partial_t u(t),w_i\rangle\varphi(t)\,dt
+\int_0^T a(u(t),w_i)\varphi(t)\,dt
=\int_0^T\langle f(t),w_i\rangle\varphi(t)\,dt.
\]
Thus, for each $i\in\mathbb{N}$, there exists a null set $\mathscr{N}_i\subset(0,T)$ such that
\[
\langle\partial_t u(t),w_i\rangle+a(u(t),w_i)=\langle f(t),w_i\rangle
\quad\forall t\in(0,T)\setminus \mathscr{N}_i.
\]
Let $\displaystyle \mathscr{N}:=\bigcup_{i=1}^\infty \mathscr{N}_i$, which is a null set in $(0,T)$. For every $t\in(0,T)\setminus \mathscr{N}$, the identity holds for all $w_i$ simultaneously, and by linearity and the density of $\operatorname{span}\{w_i\}_{i=1}^\infty$ in $H_0^1(\Omega)$, we conclude that
\begin{equation}\label{eq:weak-form}
\langle\partial_t u(t),v\rangle+a(u(t),v)=\langle f(t),v\rangle
\quad\forall v\in H_0^1(\Omega),\ \forall t\in(0,T)\setminus \mathscr{N}.
\end{equation}
\par
Let $u_1,u_2$ be two weak solutions of \eqref{eq:main-problem}, and set $w:=u_1-u_2$. Then $w$ satisfies \eqref{eq:weak-form} with $f=0$ and $w(0)=0$. Testing with $v=w(t)$ and using $\frac{1}{2}\frac{d}{dt}\|w(t)\|_{L^2(\Omega)}^2=\langle\partial_t w(t),w(t)\rangle$ together with \eqref{eq:a-properties}, we get
\[
\frac{1}{2}\frac{d}{dt}\|w(t)\|_{L^2(\Omega)}^2
+\|w(t)\|_{H_0^1(\Omega)}^2
\leq 0
\quad\text{for a.e.\ }t\in(0,T).
\]
Integrating from $0$ to $t$ gives $\|w(t)\|_{L^2(\Omega)}^2\leq \|w(0)\|_{L^2(\Omega)}^2=0$ for all $t\in[0,T]$, hence $u_1=u_2$.
\end{proof}
 \section*{Acknowledgments}
 \subsubsection*{\textbf{Financial Acknowledgments}}
 J.V. da Silva has received partial support from CNPq-Brazil under Grant No. 304035/2026-2,  Chamada CNPq/MCTI Nº 10/2023 - Faixa B - Grupos Consolidados under Grant 420014/2023-3, and by  FAPESP-Brazil under the Grant No.  2025/09344-1-Special Programs-Special Projects-First Projects-Call for Proposals (2025)-1st Cycle.
 Ritabrata Jana acknowledges the financial support of FAPESP–Brazil (Grant No. 2025/13893-0). Pedro F. Pontes was partially suported by NSFC (grant No. W2433017). 

\subsubsection*{\textbf{Data Availability Statement}}

Data sharing is not applicable to this article as no new data were created or analyzed in this study.
 
\subsubsection*{\textbf{Declaration of Generative AI}}
We used GPT-5.6 Luna Go and Google Gemini to assist with language editing and proofreading, as well as with checking and formatting references. All original ideas, mathematical results, and the underlying mathematical work are the authors’ own. The authors independently carried out, verified, and checked all mathematical arguments and calculations. AI was not used in the development of the strategy, methodology, or substantive ideas presented in the paper.
    
\bibliographystyle{abbrv}
	\bibliography{references}
\end{document}